\documentclass[11pt,a4paper]{article}
\usepackage[vmargin=24mm,hmargin=25mm]{geometry}
\usepackage{amsmath,amssymb,amsthm}
\allowdisplaybreaks[2]
\numberwithin{equation}{section}
\newtheorem{thm}{Theorem}[section]
\newtheorem{lemma}[thm]{Lemma}
\newtheorem{prop}[thm]{Proposition}
\theoremstyle{remark}
\newtheorem*{remark}{Remark}
\DeclareMathOperator{\supp}{supp}
\DeclareMathOperator{\size}{size}

\begin{document}
 \medskip

\centerline{\Large\bf Global regularity for the 2D SQG equation with arbitrarily
 }

\smallskip
\centerline{\Large\bf
 weak directional fractional dissipation}

\bigskip

\centerline{Qian Li$^{1}$, \ \ Zhihong Wen$^{2}$,\ \ Zhuan Ye$^{2}$}

\medskip
\centerline{$^1$  School of Mathematics, China University of Mining and Technology,}
 \centerline{
Xuzhou 221116, Jiangsu, China}

\smallskip
\smallskip

\centerline{$^2$ Department of Mathematics and Statistics, Jiangsu Normal University,
}

\centerline{101 Shanghai Road, Xuzhou 221116, Jiangsu, PR China}

\footnotetext{li-qian@mail.bnu.edu.cn (Q. Li), wenzhihong1989@163.com (Z. Wen), yezhuan815@126.com (Z. Ye)}

\bigskip

{\bf Abstract:}~~%
In this paper, we consider the two-dimensional surface quasi-geostrophic equation with anisotropic fractional dissipation. The aim of this work is to identify a broader range of dissipation parameters for which global regularity can be established. We prove the global well-posedness of solutions arising from arbitrary initial data as long as the dissipation in at least one coordinate direction is stronger than the critical half-order threshold. Remarkably, the dissipation in the other direction can be arbitrarily weak, with no positive lower bound on its exponent. The proof is based on a refined anisotropic frequency analysis, which exploits the interaction between the two directional dissipative effects and the transport structure of the equation. In particular, a duality framework for the backward adjoint equation, combined with entropy estimates and frequency-localized cancellations, provides the crucial control needed to close the global a priori estimates. Our result substantially enlarges the range of dissipation parameters for which global regularity is known for the
anisotropically dissipative SQG equation.

{\vskip 1mm
 {\bf 2020 Mathematics Subject Classification:}\quad 35Q35, 35B65, 35B45, 35R11, 76B03.

 }

\vskip .3in

\section{Introduction and main result}

We consider the two-dimensional surface quasi-geostrophic (SQG)
equation with fractional dissipation acting separately in the two
coordinate directions:
\begin{equation}\label{eq:sqg}
\begin{cases}
\partial_t\theta+u\cdot\nabla\theta+\mu\Lambda_1^{2a}\theta+\nu\Lambda_2^{2b}\theta=0,
   & (x,t)\in\mathbb R^2\times(0,\infty),\\
     u=\mathcal R^\perp\theta=(-\mathcal R_2\theta,\mathcal R_1\theta),\\
\theta(x,0)=\theta_0(x),
\end{cases}
\end{equation}
where $\mu,\nu>0$ and $a,b\geq 0$.
Here \(\mathcal R_j=\partial_j(-\Delta)^{-1/2}\) are the Riesz
transforms, and the directional fractional derivatives are defined by
\[
\widehat{\Lambda_j^\sigma f}(\xi)
   =|\xi_j|^\sigma\widehat f(\xi),\qquad j=1,2.
\]
Throughout this paper, we denote
\[\mathcal D=\mu\Lambda_1^{2a}+\nu\Lambda_2^{2b}.\]
The SQG equation is a fundamental active-scalar model arising in
geophysical fluid dynamics. It describes the evolution of the
temperature (or buoyancy) at the boundary of a rotating stratified
fluid; the velocity is recovered from the scalar through a
zero-order singular integral operator. In the inviscid case, the
equation has a vortex-stretching mechanism analogous to that of the
three-dimensional Euler equations, which is one reason that its
regularity theory has received sustained attention
\cite{HeldEtAl,CMT}.

For comparison, the classical SQG equation with isotropic dissipation takes the form
\[
\partial_t\theta+u\cdot\nabla\theta+\kappa\Lambda^\gamma\theta=0,
\qquad \kappa>0,\quad \gamma>0,
\]
where \(\Lambda=(-\Delta)^{1/2}\). Its scaling distinguishes the
subcritical, critical, and supercritical regimes according as
\(\gamma>1\), \(\gamma=1\), and \(\gamma<1\), respectively.
Global regularity is known in the subcritical regime
\cite{ConstantinWu}. In the critical regime, global regularity for
arbitrary smooth initial data was established through several
different approaches, including the De Giorgi method \cite{CaffarelliVasseur}, a duality method \cite{KN}, nonlocal
maximum principles \cite{KNV} and nonlinear maximum principle \cite{ConstantinVicol} (see also \cite{CTVCMP} for forced critical SQG dynamics).
The supercritical regime has also attracted considerable attention. Chae and Lee~\cite{ChaeLee} established global well-posedness for the supercritical dissipative quasi-geostrophic equation for sufficiently small initial data in a scaling-invariant Besov space. For large initial data, Coti Zelati and Vicol~\cite{CotiZelatiVicol} established a global regularity result for the supercritical SQG equation with dissipation exponents sufficiently close to the critical value, where the required closeness depends on the size of the initial data. Moreover, Dabkowski, Kiselev, Silvestre, and Vicol~\cite{Silvestre} proved global regularity for the slightly supercritical SQG equation with logarithmically supercritical dissipation. Despite these advances, the global regularity problem for the supercritical SQG equation with a fixed supercritical dissipation exponent and arbitrary large initial data remains open. We also refer to the review by Kiselev~\cite{KiselevReview} for an overview of regularity and blow-up problems for active scalar equations.

The equation studied here has a different feature:
the dissipation is anisotropic and acts through two
one-dimensional fractional operators. In particular,
the dissipative term is not the usual isotropic
fractional Laplacian, and estimates based on full
integration by parts are not directly available for
the individual directional operators. The question
is therefore not only how much dissipation is present,
but also how its distribution between the two
directions interacts with the nonlocal velocity.

There have been several studies of SQG equations with
partial and anisotropic dissipation. Wu, Xu, and Ye
\cite{WXYjmfm} established global regularity for
the SQG equation with a single full directional
Laplacian.
For the fractional anisotropic model
\eqref{eq:sqg}, Ye~\cite{Ye} proved global regularity
in the range
\begin{equation}\label{eq:ast001}
b>\left\{\aligned
&\frac{1}{2a+1},\qquad 0<a\leq \frac{1}{2},\\
&\frac{1-a}{2a},\ \qquad \frac{1}{2}<a<1,
\endaligned\right.
\end{equation}
A subsequent work~\cite[Theorem 1.1]{YeDecay}
established global regularity and time-decay estimates
in the same parameter range by means of anisotropic
fractional interpolation. In the complementary range,
\cite[Theorem 1.3]{YeDecay} obtained global solutions
under a smallness assumption on a suitable homogeneous
Sobolev norm. Amara and Benameur
\cite{AmaraBenameurGlobal} also studied global
solutions for anisotropic quasi-geostrophic equations
in Sobolev spaces, while Amara~\cite{AmaraSemi}
considered a semi-critical regime. More recently,
Li and Ye~\cite{LY2026} obtained a global regularity
result in the cylindrical critical setting
$a=b=\frac12$.

The main objective of this paper is to extend the range of admissible parameters \(a\) and \(b\) in \eqref{eq:ast001} for which global regularity can be established. More precisely, our main result is stated in the following theorem.
\begin{thm}\label{thm:global}
Let \(\mu,\nu>0\) and \(\theta_0\in H^2(\mathbb R^2)\). If \(a,b\in (0,1)\) satisfy
\begin{equation*}
\max\{a,b\}>\tfrac12,
\end{equation*}
then \eqref{eq:sqg} has a unique global solution such that, for every
\(T>0\),
\begin{equation}\label{eq:solution-class}
\theta\in C([0,T];H^2(\mathbb R^2)),\qquad
\Lambda_1^a\theta,\ \Lambda_2^b\theta\in L^2(0,T;H^2(\mathbb R^2)).
\end{equation}
\end{thm}

\begin{remark}
By the symmetry, throughout the paper we assume
\[
\frac12<a<1,\qquad 0<b\leq a.
\]
Thus, no positive lower bound on the weaker exponent \(b\) is
required. In particular, the theorem applies to arbitrarily weak
fractional dissipation in the second direction, provided that the
dissipation exponent in the first direction is strictly larger than
\(1/2\). No smallness assumption is imposed on the initial data. We also point out that the regularity requirement on the
initial data can be weakened, but we do not pursue this
here for simplicity.
\end{remark}

We now make some comments on the key ingredients of the analysis in this paper.
The proof has two main parts. We first show that the global
\(H^1\) estimate follows from a uniform bound for
\(\|\partial_2\theta\|_{L^\infty}\). Indeed, differentiating
\eqref{eq:sqg}, using the divergence-free condition, and exploiting
the horizontal dissipation gives
\[
\frac{d}{dt}\|\nabla\theta\|_{L^2}^2
+\mu\|\Lambda_1^a\nabla\theta\|_{L^2}^2
+\nu\|\Lambda_2^b\nabla\theta\|_{L^2}^2
\leq C_M\bigl(1+\|\partial_2\theta\|_{L^\infty}\bigr)
       \|\nabla\theta\|_{L^2}^2,
\]
where \(M\) depends only on the initial \(L^2\) and \(L^\infty\)
norms. The term involving \(\partial_1\theta\) is absorbed by the
horizontal dissipation precisely because \(a>1/2\). Thus the
remaining task is to establish a bound for
\(\|\partial_2\theta\|_{L^\infty}\) that is uniform in time and does
not depend on higher Sobolev norms of the solution.

The second part is a frequency-localized estimate for this vertical
derivative. We decompose \(\theta\) into dyadic vertical frequency
bands \(P_V\theta\) and introduce the weighted quantities
\[
w_V=1+(V/N_0)^2,\qquad
g_V=w_VP_V\theta,\qquad
Z(t)=\sup_V\|g_V(t)\|_{L^\infty},
\]
where \(N_0\) is a large dyadic threshold. The quadratic growth of
\(w_V\) is chosen so that a uniform bound for \(Z\) implies
\[
\|\partial_2\theta(t)\|_{L^\infty}
\lesssim Z(t)\sum_V\frac{V}{w_V}
\lesssim N_0Z(t).
\]
A bootstrap argument therefore reduces the problem to improving the
bound for each high vertical frequency band.

To estimate a pointwise value of \(g_N\), we first replace point
evaluation by averaging against a smooth probability density
localized near the point. We then solve the backward adjoint
equation with this density as terminal data. The adjoint solution
remains nonnegative and has unit mass. More importantly, its entropy
dissipation controls both
\(\Lambda_1^a\sqrt p\) and \(\Lambda_2^b\sqrt p\) in
\(L^2\) over a short time interval. This dual formulation is
particularly useful because it allows us to exploit the two
directional dissipations separately while retaining the transport
structure of the original equation.

A key cancellation is obtained by subtracting the square of a low
frequency part of \(\sqrt p\). If a function \(W\) is supported away
from zero frequency in one coordinate direction, and \(\eta\) is
sufficiently low frequency in that direction, then
\[
\int_{\mathbb R^2}W\eta^2\,dx=0,\qquad
\langle p,W\rangle
=\int_{\mathbb R^2}W(\sqrt p-\eta)(\sqrt p+\eta)\,dx.
\]
Applied first in the vertical direction, this estimate controls the
value of a high vertical band at an earlier time. The horizontal
version is used in the commutator estimate. In the latter estimate,
one must also control products of input frequency blocks. When two
large horizontal frequencies interact and nearly cancel, the
product need not have large output frequency. We therefore obtain
horizontal difference estimates for the individual inputs by pairing
their squares with the adjoint density. This produces a factor
\(K^{-a}\) for each large horizontal input, and hence a factor
\(K^{-2a}\) when two such inputs occur. When only one input has
large horizontal frequency, the output retains that frequency and
the horizontal low-frequency cancellation can be applied directly.

The remaining frequency sum balances the low horizontal frequencies,
which are controlled by the length of the time interval, against the
high horizontal frequencies, which gain the factor \(K^{-2a}\).
We take \(T_N=N^{-2b}(1+\log N)^2\) and choose the horizontal
splitting frequency by balancing the power contributions
\(N^{-2b}K_0\) and \(K_0^{1-2a}\). This gives
\begin{equation}\label{eq:balance}
K_0=N^{b/a},\qquad
N^{-2b}K_0=K_0^{1-2a}=N^{-\rho},
\qquad
\rho=\frac{b(2a-1)}{a}>0.
\end{equation}
The actual low-frequency contribution is \(T_NK_0=(1+\log N)^2N^{-\rho}\),
so the two contributions agree up to logarithmic factors. The positivity of \(\rho\), which is
equivalent to \(a>1/2\) and \(b>0\), makes the frequency sums
convergent and allows the bootstrap to close. This is the mechanism
that permits the weaker exponent \(b\) to be arbitrarily small.\\

Throughout this paper, we take
\[
\widehat f(\xi)=\int_{\mathbb R^2}e^{-ix\cdot\xi}f(x)\,dx,
\qquad
\langle f,g\rangle=\int_{\mathbb R^2}fg\,dx.
\]
We write \(A\lesssim B\) for
\(A\leq CB\). Implicit constants may depend on
\(a,b,\mu,\nu\), the fixed cutoff functions, and the indicated
Sobolev orders; any further dependence will be stated explicitly.
Unless otherwise specified, all frequency scales \(K,L,N,R,S,V\)
are dyadic numbers.\\

The paper is organized as follows. Section~\ref{sec:reduction}
reduces the global \(H^1\) estimate to a uniform bound for
\(\|\partial_2\theta\|_{L^\infty}\). Section~\ref{sec:vertical}
introduces the weighted vertical frequency bootstrap and reduces a
pointwise estimate to a dual pairing. Section~\ref{sec:adjoint}
establishes the entropy estimate for the adjoint equation and the
two pairing identities. Section~\ref{sec:product} derives the
horizontal difference estimates for products of frequency blocks,
while Section~\ref{sec:source} estimates and sums the commutator
terms. Finally, Section~\ref{sec:end} closes the bootstrap and
proves global continuation. The proof of the Riesz-transform
estimate used in the argument is given in Appendix~\ref{app22}.

\section{Reduction to one vertical derivative}\label{sec:reduction}

We first recall the local existence result (see \cite[Proposition B1]{Ye}).
\begin{lemma}[Local existence]
\label{lem:local-existence}
Let $\mu,\nu>0$ and $\theta_0\in H^2(\mathbb R^2)$. If $\frac12<a<1, \, 0<b\leq a$,
then there exists a positive time $T_0=T_0(\|\theta_0\|_{H^2})>0$
such that the Cauchy problem \eqref{eq:sqg} admits a unique
strong solution $\theta$ on $[0,T_0]$ satisfying
\[
\theta\in C([0,T_0];H^2(\mathbb R^2)), \qquad
\Lambda_1^a\theta,\ \Lambda_2^b\theta\in L^2(0,T_0;H^2(\mathbb R^2)).
\]
\end{lemma}

Starting from the local solution provided by Lemma~\ref{lem:local-existence}, we establish higher-order regularity for every positive time.

\begin{lemma}[Positive-time smoothing]
\label{lem:positive-time-smoothing}
Let $\theta$ be the local strong solution to
\eqref{eq:sqg} on $[0,T_0]$ given by
Lemma~\ref{lem:local-existence}.
Then, for every $0<\tau<T_0$ and every $m>2$,
\[
\theta(\tau)\in H^m(\mathbb R^2).
\]
\end{lemma}

\begin{proof}
It follows from \cite[Proposition 3.4]{Ye} that
\begin{eqnarray}\label{tsdj098}
 \frac{d}{dt}\|\Delta\theta(t)\|_{L^{2}}^{2}+
 \mu\|\Lambda_{1}^{a}\Delta\theta\|_{L^{2}}^{2}+
 \nu\|\Lambda_{2}^{b}\Delta\theta\|_{L^{2}}^{2}
\leq C
\|\nabla\theta\|_{L^2}^{\frac{2(2a-1)}{4a-1}}(1+\|\Lambda_{1}^{a}\nabla\theta\|_{L^2}^{ 2})\,\|\Delta \theta\|_{L^2}^{2}.
\end{eqnarray}
We point out that the derivation of \eqref{tsdj098} in \cite[Proposition 3.4]{Ye} requires only $a>\frac{1}{2}$, without the lower bound of $b$.
We derive from \eqref{tsdj098} that for any $t\in[0,T_{0}]$
\begin{eqnarray}\label{t3326t017}
\|\Delta\theta(t)\|_{L^{2}}^{2}+ \int_{0}^{t}{(\mu\|\Lambda_{1}^{a}\Delta\theta(
\tau)\|_{L^{2}}^{2}+\nu\|\Lambda_{2}^{b}\Delta\theta(
\tau)\|_{L^{2}}^{2})\,d\tau}\leq C(\theta_{0}).
\end{eqnarray}
It follows from \eqref{tsdj098} that
\begin{align}
 \frac{d}{dt}(t\|\Delta\theta(t)\|_{L^{2}}^{2})+
 t\mu\|\Lambda_{1}^{a}\Delta\theta\|_{L^{2}}^{2}+
 t\nu\|\Lambda_{2}^{b}\Delta\theta\|_{L^{2}}^{2}
\leq&C
\|\nabla\theta\|_{L^2}^{\frac{2(2a-1)}{4a-1}}(1+\|\Lambda_{1}^{a}\nabla\theta\|_{L^2}^{ 2})\,(t\|\Delta \theta\|_{L^2}^{2})\nonumber\\&+ \|\Delta \theta\|_{L^2}^{2},\nonumber
\end{align}
which along with \eqref{t3326t017} and Gronwall's inequality shows
\begin{align}\label{fg785t}
t \|\Lambda^{2}\theta(t)\|_{L^{2}}^2+
 \int_0^t\tau \big(\mu\|\Lambda_1^a\Lambda^{2}\theta\|_{L^{2}}^2+
\nu\|\Lambda_2^b\Lambda^{2}\theta\|_{L^{2}}^2\big)(\tau)\,d\tau
\leq C(\theta_{0}).
\end{align}
We next claim the time integrability of the Lipschitz norms
  \begin{eqnarray}  \label{sdghd61}
 \int_{0}^{T_{0}}\big(\|\nabla \theta(\tau)\|_{L^{\infty}} +\|\nabla u(\tau)\|_{L^{\infty}}\big)\,d\tau\leq
C(T_{0},\,\theta_{0}).
\end{eqnarray}
To prove \eqref{sdghd61}, we use the following anisotropic Sobolev inequality (see \cite{Ye}): if \(\delta_1,\delta_2>0\) satisfy
\[
\frac1{\delta_1}+\frac1{\delta_2}<2,
\]
then
\[
\|f\|_{L^\infty}
\leq C
\|f\|_{L^2}^{1-\frac1{2\delta_1}-\frac1{2\delta_2}}
\|\Lambda_1^{\delta_1}f\|_{L^2}^{\frac1{2\delta_1}}
\|\Lambda_2^{\delta_2}f\|_{L^2}^{\frac1{2\delta_2}}.
\]
We denote
\[
\alpha_1=\frac1{2(1+a)},\qquad
\alpha_2=\frac1{2(1+b)},\qquad
\sigma=\alpha_1+\alpha_2.
\]
Since \(a,b>0\), we have \(0<\sigma<1\). Applying the above inequality with \(\delta_1=1+a\), \(\delta_2=1+b\), and \(f=\nabla\theta\), we obtain
\[
\begin{aligned}
\|\nabla\theta\|_{L^\infty}
\leq C
\|\nabla\theta\|_{L^2}^{1-\sigma}
\|\Lambda_1^{1+a}\nabla\theta\|_{L^2}^{\alpha_1}
\|\Lambda_2^{1+b}\nabla\theta\|_{L^2}^{\alpha_2}
\leq C
\|\nabla\theta\|_{L^2}^{1-\sigma}
\|\Lambda_1^a\Delta\theta\|_{L^2}^{\alpha_1}
\|\Lambda_2^b\Delta\theta\|_{L^2}^{\alpha_2}.
\end{aligned}
\]
Consequently, with
\[
p=\frac{2}{\sigma}
=\frac{4(1+a)(1+b)}{2+a+b}>2,
\]
Young's inequality gives
\[
\|\nabla\theta\|_{L^p(0,T_0;L^\infty)}
\leq C(T_0,\theta_0).
\]
Recall that \(u=\mathcal R^\perp\theta\), we have
\[
\begin{aligned}
\|\nabla u\|_{L^2}
\leq C\|\nabla\theta\|_{L^2}, \qquad
\|\Lambda_1^{1+a}\nabla u\|_{L^2}
 \leq C\|\Lambda_1^a\Delta\theta\|_{L^2}, \qquad
\|\Lambda_2^{1+b}\nabla u\|_{L^2}
 \leq C\|\Lambda_2^b\Delta\theta\|_{L^2}.
\end{aligned}
\]
Applying the same anisotropic Sobolev inequality to \(f=\nabla u\), we similarly obtain
\[
\|\nabla u\|_{L^p(0,T_0;L^\infty)}
\leq C(T_0,\theta_0).
\]
Thus, we get
\[
\begin{aligned}
 \int_0^{T_0}
\left(
\|\nabla\theta(t)\|_{L^\infty}
+\|\nabla u(t)\|_{L^\infty}
\right)\,dt \leq
T_0^{1-\frac1p}
\left(
\|\nabla\theta\|_{L^p(0,T_0;L^\infty)}
+\|\nabla u\|_{L^p(0,T_0;L^\infty)}
\right) \leq C(T_0,\theta_0).
\end{aligned}
\]
We now establish the following iterative estimates. Suppose that, for every $t\in[0,T_{0}]$,
\begin{align}\label{klhg11}
t^{k}\|\Lambda^{(k-1)b+2}\theta(t)\|_{L^{2}}^2+
 \int_0^t\tau^{k}\big(\mu\|\Lambda_1^a\Lambda^{(k-1)b+2}\theta\|_{L^{2}}^2+
\nu\|\Lambda_2^b\Lambda^{(k-1)b+2}\theta\|_{L^{2}}^2\big)(\tau)\,d\tau
\leq C_{k},
\end{align}
then we have
 \begin{align}\label{klhg12}
t^{k+1}\|\Lambda^{kb+2}\theta(t)\|_{L^{2}}^2+
 \int_0^t\tau^{k+1}\big(\mu\|\Lambda_1^a\Lambda^{kb+2}\theta\|_{L^{2}}^2+
\nu\|\Lambda_2^b\Lambda^{kb+2}\theta\|_{L^{2}}^2\big)(\tau)\,d\tau
\leq C_{k+1}.
\end{align}
Using the following fact
\[
|\xi|^{2b}
\lesssim
1+|\xi_1|^{2a}+|\xi_2|^{2b},
\qquad 0<b\leq a,
\]
we have
\[
\begin{aligned}
\|\Lambda^{kb+2}\theta\|_{L^{2}}^2
\lesssim
\|\Lambda_1^a\Lambda^{(k-1)b+2}\theta\|_{L^{2}}^2 +\|\Lambda_2^b\Lambda^{(k-1)b+2}\theta\|_{L^{2}}^2 +\|\Lambda^{(k-1)b+2}\theta\|_{L^{2}}^2,
\end{aligned}
\]
which together with \eqref{klhg11} yields
 \begin{eqnarray}\label{t33sdfby121}
\int_{0}^{T_{0}}{\tau^{k}\|\Lambda^{kb+2}\theta(
\tau)\|_{L^{2}}^{2} \,d\tau}\leq
C.
\end{eqnarray}
The basic $\dot{H}^{kb+2}$-estimate of the system (\ref{eq:sqg}) reads
\begin{align*}
\frac{1}{2}\frac{d}{dt}\|\Lambda^{kb+2}\theta(t)\|_{L^{2}}^{2}+
 \mu\|\Lambda_{1}^{a}\Lambda^{kb+2}\theta\|_{L^{2}}^{2}+
 \nu\|\Lambda_{2}^{b}\Lambda^{kb+2}\theta\|_{L^{2}}^{2}\leq  C(\|\nabla u\|_{L^{\infty}}+\|\nabla \theta\|_{L^{\infty}})\|\Lambda^{kb+2}\theta\|_{L^{2}}^{2},
\end{align*}
which yields
\begin{align}\label{dfxzyu57}
&\frac{1}{2}\frac{d}{dt}(t^{k+1}\|\Lambda^{kb+2}\theta(t)\|_{L^{2}}^{2})+
 t^{k+1}\mu \|\Lambda_{1}^{a}\Lambda^{kb+2}\theta\|_{L^{2}}^{2}+
 t^{k+1}\nu\|\Lambda_{2}^{b}\Lambda^{kb+2}\theta\|_{L^{2}}^{2}\nonumber\\
 &\leq (k+1)t^{k}\|\Lambda^{kb+2}\theta(t)\|_{L^{2}}^{2}+  C(\|\nabla u\|_{L^{\infty}}+\|\nabla \theta\|_{L^{\infty}})(t^{k+1}\|\Lambda^{kb+2}\theta\|_{L^{2}}^{2}).
\end{align}
For simplicity, we set
\[
X_k(t)=\|\Lambda^{kb+2}\theta(t)\|_{L^2}^2,
\qquad \mathcal D_k(t)=\mu \|\Lambda_{1}^{a}\Lambda^{kb+2}\theta(t)\|_{L^{2}}^{2}+
\nu\|\Lambda_{2}^{b}\Lambda^{kb+2}\theta(t)\|_{L^{2}}^{2},\]
\[A(t)=\|\nabla u(t)\|_{L^\infty}
+\|\nabla\theta(t)\|_{L^\infty}.
\]
Combining \eqref{sdghd61} and \eqref{t33sdfby121}, we have
\[
A\in L^1(0,T_0),\qquad
\int_0^{T_0}t^kX_k(t)\,dt<\infty.
\]
Hence, \eqref{dfxzyu57} reduces to
\begin{equation}\label{eq:weighted-higher-order}
\frac{d}{dt}\big(t^{k+1}X_k(t)\big)
+t^{k+1}\mathcal D_k(t)
\leq C(k+1)t^kX_k(t)
+CA(t)t^{k+1}X_k(t).
\end{equation}
Since $f(t)=t^kX_k(t)$ belongs to $L^1(0,T_0)$,
we can choose a sequence of Lebesgue points
$t_n\downarrow0$ such that
\begin{equation}\label{eq:vanishing-weighted-boundary}
t_nf(t_n)\longrightarrow0.
\end{equation}
Indeed, otherwise there would exist $\varepsilon>0$
and $\delta>0$ such that
$t f(t)\geq\varepsilon$ for almost every
$t\in(0,\delta)$, which would imply
\[
\int_0^\delta f(t)\,dt
\geq \varepsilon\int_0^\delta\frac{dt}{t}
=\infty,
\]
a contradiction.
Integrating \eqref{eq:weighted-higher-order} over
$[t_n,t]$, we find
\begin{align}
t^{k+1}X_k(t)
 + \int_{t_n}^t s^{k+1}\mathcal D_k(s)\,ds
&\leq t_n^{k+1}X_k(t_n)
+C(k+1)\int_{t_n}^t s^kX_k(s)\,ds
\nonumber\\
&\quad
+C\int_{t_n}^t A(s)s^{k+1}X_k(s)\,ds.
\label{eq:weighted-integrated}
\end{align}
Applying Gronwall's inequality on $[t_n,t]$ yields
\begin{align}
t^{k+1}X_k(t)
\leq
\left[
t_n^{k+1}X_k(t_n)
+C(k+1)\int_{t_n}^t s^kX_k(s)\,ds
\right]
\exp\left(C\int_{t_n}^t A(s)\,ds\right).
\label{eq:weighted-gronwall}
\end{align}
Since $A\in L^1(0,T_0)$ and
$t^kX_k(t)\in L^1(0,T_0)$, we may let $n\to\infty$
in \eqref{eq:weighted-gronwall}. Using
\eqref{eq:vanishing-weighted-boundary}, we obtain
\begin{equation*}
t^{k+1}X_k(t)
\leq
C\int_0^t s^kX_k(s)\,ds,
\qquad 0<t\leq T_0,
\end{equation*}
where $C$ depends on
$\|A\|_{L^1(0,T_0)}$.
In particular,
\begin{equation}\label{eq:weighted-sup-conclusion}
\sup_{0<t\leq T_0}
t^{k+1}\|\Lambda^{kb+2}\theta(t)\|_{L^2}^2
<\infty.
\end{equation}
Furthermore, by \eqref{eq:weighted-sup-conclusion}
and $A\in L^1(0,T_0)$, we have
\[
\int_0^{T_0}A(t)t^{k+1}X_k(t)\,dt<\infty.
\]
Returning to \eqref{eq:weighted-integrated} and
letting $n\to\infty$, we obtain, by the monotone
convergence theorem,
\begin{equation}\label{eq:weighted-dissipation-conclusion}
\int_0^{T_0}t^{k+1}\mathcal D_k(t)\,dt<\infty.
\end{equation}
Combining \eqref{eq:weighted-sup-conclusion} and \eqref{eq:weighted-dissipation-conclusion} gives the desired bound \eqref{klhg12}. Notice that when $k=1$, it corresponds to \eqref{fg785t}.
For any $m>2$, choose an integer $k$ such that
\[
k=\left[\frac{m-2}{b}\right]+1.
\]
Then $kb+2>m$. By interpolation, we obtain,
for every $t\in(0,T_0]$,
\begin{align*}
 t^{\frac{m(k+1)}{2(kb+2)}}
\|\Lambda^m\theta(t)\|_{L^2} \leq
C\|\theta(t)\|_{L^2}^{1-\frac{m}{kb+2}}
\left(
t^{k+1}
\|\Lambda^{kb+2}\theta(t)\|_{L^2}^2
\right)^{\frac{m}{2(kb+2)}} \leq C(\theta_0).
\end{align*}
In particular, for every $\tau>0$,
\[
\sup_{\tau\leq t\leq T_0}
\|\theta(t)\|_{H^m}<\infty.
\]
Thus $\theta(\tau)\in H^m(\mathbb R^2)$ for every
$0<\tau<T_0$, as desired.
This completes the proof of Lemma~\ref{lem:positive-time-smoothing}.
\end{proof}

We next state some basic energy estimates (see \cite{Ye,YeDecay}).
\begin{lemma}\label{lem:energy}
Let \(\theta\) be the solution of \eqref{eq:sqg}. Then
\begin{align}
\|\theta(t)\|_{L^{2}}^2+
2\int_0^t\big(\mu\|\Lambda_1^a\theta\|_{L^{2}}^2+
\nu\|\Lambda_2^b\theta\|_{L^{2}}^2\big)\,d\tau
&=\|\theta_{0}\|_{L^{2}}^2,\label{eq:L2-identity}\\
\|\theta(t)\|_{L^{p}}&\leq\|\theta_{0}\|_{L^{p}}
\qquad (2\leq p\leq\infty). \label{eq:maximum}
\end{align}
\end{lemma}

We denote
\[
M\triangleq 1+\|\theta_{0}\|_{L^{2}}+\|\theta_{0}\|_{L^{\infty}}.
\]
In what follows, the constants may depend on $M$
as well as on the parameters of the equation and the
indicated norms of $\theta(t_*)$.
By \eqref{eq:maximum}, we have
\[\|\theta(t)\|_{L^{2}}+\|\theta(t)\|_{L^{\infty}}
\leq M.\]

To state the frequency cutoffs in one variable, we fix a smooth even function \(\chi\), nonincreasing on \([0,\infty)\) satisfying
\[
 {\bf1}_{[-1,1]}\leq\chi\leq {\bf1}_{[-2,2]} .
\]
For dyadic \(R=1,2,4,\ldots\), we put
\[
\chi_1(z)=\chi(z),\qquad
\chi_R(z)=\chi(z/R)-\chi(2z/R)\quad(R>1).
\]
Since \(\chi\) is nonincreasing on \([0,\infty)\), each \(\chi_R\) is
nonnegative, and for every dyadic \(H\)
\[
 \sum_{R\leq H}\chi_R(z)=\chi(z/H),\qquad
 \supp\chi_R\subset\{R/2\leq |z|\leq 2R\}\quad(R>1).
\]
We use \(K\) for horizontal and \(V\) for vertical scales:
\[
\widehat{Q_K f}(\xi)=\chi_K(\xi_1)\widehat{f}(\xi),\quad
\widehat{P_Vf}(\xi)=\chi_V(\xi_2)\widehat{f}(\xi),\quad
\widehat{Q_{\leq H}f}(\xi)=\sum_{K\leq H}\widehat{Q_K f}(\xi)=\chi(\xi_1/H)\widehat{f}(\xi).
\]
The blocks at scale \(1\) contain the origin, and
\[
 \supp\widehat{P_Vf}\subset\mathbb R\times\supp\chi_V,\qquad
 \supp\widehat{Q_Kf}\subset\supp\chi_K\times\mathbb R .
\]
The vertical kernels are
\begin{align}\label{eq:astyng78}
 k_1=\check\chi,\qquad k_V(y)=V k(Vy)\quad(V>1),
\end{align}
where $k=\mathcal F^{-1}[\chi(\cdot)-\chi(2\,\cdot)]$. Moreover, it holds
\[\|k_V\|_{L^{1}}+V^{-1}\|k_V'\|_{L^{1}}\leq C_\chi \]
with \(C_\chi\geq1\). Similarly, the same results are valid for the horizontal kernels.

\begin{lemma}[Bernstein estimates]
Let \(1\leq p\leq\infty\), then we have
\begin{align}\label{eq:cutoffs}
\|P_V f\|_{L^{p}}&\leq C_\chi\|f\|_{L^{p}},&
\|\partial_2P_V f\|_{L^{p}}&\leq C V\|P_V f\|_{L^{p}},\notag\\
\|Q_K f\|_{L^{p}}&\leq C_\chi\|f\|_{L^{p}},&
\|\partial_1Q_K f\|_{L^{p}}&\leq C K\|Q_K f\|_{L^{p}},
\end{align}
\begin{equation}\label{eq:qsum}
\sum_K\|Q_K f\|_{L^{2}}^2\leq\|f\|_{L^{2}}^2,\qquad
\sum_{K>1}K^{2a}\|Q_K f\|_{L^{2}}^2\leq 2^{2a}\|\Lambda_1^a f\|_{L^{2}}^2.
\end{equation}
\end{lemma}

\begin{proof}
The first inequality in \eqref{eq:cutoffs} follows from Young's
inequality and the \(L^1\) bound for the kernels. Regarding the derivative,
noting that \(\chi(z/(2V))=1\) on \(\supp\chi_V\subset[-2V,2V]\), we have
\[
 i\xi_2\chi_V(\xi_2)=i\xi_2\chi(\xi_2/(2V))\,\chi_V(\xi_2),\qquad
 \partial_2P_Vf=\big(\partial_2\,[2V\check\chi(2V\,\cdot)]\big)*_2P_Vf,
\]
and \(\|\partial_y[2V\check\chi(2Vy)]\|_{L^1_y}=2V\|\check\chi'\|_{L^{1}}\).
The horizontal case can be handled by a similar argument.
As for \eqref{eq:qsum}, the \(\chi_K\) are nonnegative and sum to one. We thus derive
\[\sum_K\chi_K^2\leq \left(\sum_K\chi_K\right)^2=1.\]
Moreover,
\(K\leq2|\xi_1|\) on \(\supp\chi_K\) for \(K>1\). Therefore, \eqref{eq:qsum} follows from Plancherel's theorem.
\end{proof}

 \begin{lemma}[A differential inequality involving $H^{1}$-norm]
If \(a>1/2\), then the following estimate holds:
\begin{equation}\label{eq:H1-bound}
\frac d{dt}\|\nabla\theta\|_{L^{2}}^2
 +\mu\|\Lambda_1^a\nabla\theta\|_{L^{2}}^2
 + \nu\|\Lambda_2^b\nabla\theta\|_{L^{2}}^2
 \leq C_M\big(1+\|\partial_2\theta\|_{L^{\infty}}\big)
               \|\nabla\theta\|_{L^{2}}^2.
\end{equation}
\end{lemma}
 \begin{proof}
For \(i=1,2\) the differentiated equation reads
\[
(\partial_t+u\cdot\nabla+\mathcal D)\partial_i\theta
   =-\sum_{j=1}^2\partial_i u_j\,\partial_j\theta .
\]
Keeping in mind
\[
\int_{\mathbb R^2} \partial_i\theta\,\mathcal D\partial_i\theta\,dx
   =\mu\|\Lambda_1^a\partial_i\theta\|_{L^{2}}^2
        +\nu\|\Lambda_2^b\partial_i\theta\|_{L^{2}}^2,
\]
we obtain
\begin{equation}\label{eq:H1-identity}
\frac{1}{2}\frac d{dt}\|\nabla\theta\|_{L^{2}}^2
 +\mu\|\Lambda_1^a\nabla\theta\|_{L^{2}}^2
 +\nu\|\Lambda_2^b\nabla\theta\|_{L^{2}}^2
 =-\sum_{i,j=1}^2\int_{\mathbb R^2}
      \partial_i u_j\,\partial_j\theta\,\partial_i\theta\,dx .
\end{equation}
Thanks to $u=(-\mathcal R_2\theta,\mathcal R_1\theta)$, we get by the \(L^3\) bound for the Riesz transforms
\cite[Chapters II--III]{Stein} that
\[
\left|\sum_{i,j=1}^2\int_{\mathbb R^2}
      \partial_i u_j\,\partial_j\theta\,\partial_i\theta\,dx\right|
 \lesssim \|\nabla u\|_{L^{3}}\|\nabla\theta\|_{L^{3}}^2
 \leq C_1\big(\|\partial_1\theta\|_{L^{3}}^3+
                    \|\partial_2\theta\|_{L^{3}}^3\big).
\]
The term $\|\partial_1\theta\|_{L^{3}}^3$ can be estimated more favorably. Indeed, by the 1D interpolation inequality, we have
\begin{align*}
\|\partial_1\theta\|_{L_{x_{1}}^{3}}\leq C\|\theta\|_{L_{x_{1}}^{\infty}}^{\frac{1}{3}}
\|\Lambda_1^{\frac{1}{2}}\partial_1\theta\|_{L_{x_{1}}^{2}}^{\frac{2}{3}},
\end{align*}
which implies
\begin{align*}
\|\partial_1\theta\|_{L_{x_{2}}^{3}L_{x_{1}}^{3}}\leq C\|\theta\|_{L_{x_{2}}^{\infty}L_{x_{1}}^{\infty}}^{\frac{1}{3}}
\|\Lambda_1^{\frac{1}{2}}\partial_1\theta\|_{L_{x_{2}}^{2}L_{x_{1}}^{2}}
^{\frac{2}{3}}.
\end{align*}
This ensures
\begin{align*}
\|\partial_1\theta\|_{L^{3}}\leq C\|\theta\|_{L^{\infty}}^{\frac{1}{3}}
\|\Lambda_1^{\frac{1}{2}}\partial_1\theta\|_{L^{2}}
^{\frac{2}{3}},
\end{align*}
which together with \(a>1/2\) implies
\begin{align*}
\|\partial_1\theta\|_{L^{3}} &\leq C\|\theta\|_{L^{\infty}}^{\frac{1}{3}}
\left(\|\partial_1\theta\|_{L^{2}}^{\frac{2a-1}{2a}}\|\Lambda_1^{a}
\partial_1\theta\|_{L^{2}}^{\frac{1}{2a}}\right)
^{\frac{2}{3}} \\
&\leq C\|\theta\|_{L^{\infty}}^{\frac{1}{3}}
\left(\|\nabla\theta\|_{L^{2}}^{\frac{2a-1}{2a}}\|\Lambda_1^{a}
\nabla\theta\|_{L^{2}}^{\frac{1}{2a}}\right)
^{\frac{2}{3}}.
\end{align*}
We thus get
\[C_1\|\partial_1\theta\|_{L^{3}}^3
  \leq \tfrac\mu2\|\Lambda_1^a\nabla\theta\|_{L^{2}}^2
       +C_M\|\nabla\theta\|_{L^{2}}^2.\]
However, the vertical term $\|\partial_2\theta\|_{L^{3}}^3$ is bounded crudely as
\begin{align*}
 C_1\|\partial_2\theta\|_{L^{3}}^3
 &\leq C_1\|\partial_2\theta\|_{L^{\infty}}\|\partial_2\theta\|_{L^{2}}^2
 \leq C_1\|\partial_2\theta\|_{L^{\infty}}\|\nabla\theta\|_{L^{2}}^2.
\end{align*}
Substituting the above two estimates into \eqref{eq:H1-identity} yields \eqref{eq:H1-bound}.
\end{proof}

As a result of \eqref{eq:H1-bound}, a global continuation is reduced to the following estimate.

\begin{prop}\label{prop:vertical}
Let $\theta$ be a smooth solution of \eqref{eq:sqg}
on $[t_*,T]$, where $0<t_*<\min\{T,T_0\}$.
If
\[
\frac12<a<1,\qquad 0<b\leq a,
\]
then the following bound holds:
\begin{equation}\label{asd782}
\sup_{t_*\leq t\leq T}
\|\partial_2\theta(t)\|_{L^\infty}
\leq C_*,
\end{equation}
where $C_*$ depends only on $\mu,\ \nu,\ a,\ b,\
\|\theta_0\|_{H^2},
\|\theta(t_*)\|_{H^6}$ and the Littlewood--Paley cutoffs, but is independent of
the terminal time $T$.
\end{prop}

Sections~\ref{sec:vertical}--\ref{sec:end} are devoted to
the proof of Proposition~\ref{prop:vertical}.
Throughout the proof, constants may depend on
$a,b,\mu,\nu$, the Littlewood--Paley cutoffs, and the
relevant lower-order norms of the initial data.
Higher-order Sobolev regularity is used only as an
auxiliary tool to justify the frequency decompositions,
limiting arguments, and continuity properties.
More precisely, for initial data in
$H^2(\mathbb R^2)$,
such higher-order regularity is invoked only at positive
times, where it is provided by the smoothing effect of
the equation (see Lemma \ref{lem:positive-time-smoothing}). The resulting a priori estimates are
required to be independent of these higher-order Sobolev
norms. The key point is to derive bounds in terms of
the lower-order data and the assumed control of
\[
\sup_{t_*\leq t<T}
\|\partial_2\theta(t)\|_{L^\infty},
\]
thereby establishing the continuation criterion and
excluding finite-time breakdown.

\section{A single weight for all vertical frequencies}\label{sec:vertical}

\subsection{Choosing the weight}

We fix a dyadic \(N_0\geq32\), which will be chosen from the starting data in
Section~\ref{sec:end}. For every vertical scale \(V\), we define
\begin{equation*}
w_V=1+(V/N_0)^2,\qquad g_V=w_V P_V\theta.
\end{equation*}
Since \(\partial_2\theta=\sum_V\partial_2P_V\theta\), we deduce from \eqref{eq:cutoffs} that
\begin{equation}\label{eq:vert-derivative}
\|\partial_2\theta\|_{L^{\infty}}
 \leq \sum_V\|\partial_2P_V\theta\|_{L^{\infty}}
 \lesssim \sum_V\frac{V}{w_V}\|g_V\|_{L^{\infty}} .
\end{equation}
We state three elementary properties of the weight.
The first one is
\[V/w_V\leq\min\{V,N_0^2/V\}.\]
 Second, if \(V\leq cR\) with
\(c\geq1\), then \(1+(V/N_0)^2\leq c^2[1+(R/N_0)^2]\), which gives
\begin{equation}\label{eq:weight-ratio}
w_V\leq c^2w_R,\qquad
\frac{w_V}{w_R w_S}\leq\frac{c^2}{w_S}\qquad(V\leq cR).
\end{equation}
Finally, if \(N_0=2^{j_0}\), we have
\begin{align}
\sum_R\frac1{w_R}
&\leq C(1+\log N_0),
\label{eq:sum-weights}\\
\sum_R\frac R{w_R}
&\leq 3N_0.
\label{eq:sum-weights-R}
\end{align}
For completeness, we provide the details leading to
\eqref{eq:sum-weights} and \eqref{eq:sum-weights-R}.
Since $w_R\geq1$ and $w_{2^kN_0}
=1+2^{2k}\geq 2^{2k}$, we have
\[
\begin{aligned}
\sum_{R }\frac1{w_R}
&=
\sum_{j=0}^{j_0}\frac1{w_{2^j}}
+\sum_{k=1}^{\infty}
\frac1{w_{2^kN_0}} \leq
\sum_{j=0}^{j_0}1
+\sum_{k=1}^{\infty}2^{-2k}\\
&=
j_0+1+\frac13 \leq C(1+\log N_0).
\end{aligned}
\]
Similarly, for the second sum, we estimate the
low-frequency contribution by
\[
\sum_{j=0}^{j_0}\frac{2^j}{w_{2^j}}
\leq
\sum_{j=0}^{j_0}2^j
=2^{j_0+1}-1
=2N_0-1.
\]
For the high-frequency contribution, writing
$R=2^kN_0$ with $k\geq1$, we obtain
\[
\begin{aligned}
\sum_{k=1}^{\infty}
\frac{2^kN_0}{w_{2^kN_0}}
 \leq
N_0\sum_{k=1}^{\infty}
\frac{2^k}{2^{2k}} =
N_0\sum_{k=1}^{\infty}2^{-k} =N_0.
\end{aligned}
\]
Combining the above two estimates gives
\[
\sum_{R}\frac{R}{w_R}
\leq (2N_0-1)+N_0
\leq 3N_0.
\]

\subsection{The bootstrap}\label{sec:bootstrap}
We denote
\[
B\triangleq 4 C_\chi M,\qquad Z(t)\triangleq \sup_V\|g_V(t)\|_{L^{\infty}} .
\]
For \(V\leq N_0\), we have \(w_V\leq2\). We derive from
\eqref{eq:cutoffs} and \eqref{eq:maximum} that
\begin{equation}\label{eq:low-auto}
\|g_V(t)\|_{L^{\infty}}\leq 2C_\chi\|\theta(t)\|_{L^{\infty}}\leq B/2 .
\end{equation}
For \(V>1\), taking advantage of
\(H^2(\mathbb R^2)\hookrightarrow L^\infty\) and
\(w_V\leq1+V^2\), we conclude that
\begin{equation}\label{eq:smooth-tail}
\|g_V(t)\|_{L^{\infty}}
 \lesssim (1+V^2)\|P_V\theta(t)\|_{H^2}
 \lesssim (1+V^2)V^{-4}\|\theta(t)\|_{H^6}
\leq C V^{-2}\|\theta(t)\|_{H^6},
\end{equation}
where we have used the fact \(|\xi|\geq|\xi_2|\geq V/2\) on the Fourier
support of \(P_V\theta\).

\begin{lemma}\label{lem:bootstrap}
Choose \(N_0\) so large that \(CN_0^{-2}\|\theta(t_*)\|_{H^6}\leq B/2\),
where \(C\) is the constant in \eqref{eq:smooth-tail}. Then
\(Z\in C([t_*,T])\) and \(Z(t_*)\leq B/2\). Suppose moreover that for
every \(t\in[t_*,T]\)
\begin{equation}\label{eq:assumption}
Z(s)\leq B\quad (t_*\leq s\leq t)
\qquad\Longrightarrow\qquad Z(t)\leq B/2 .
\end{equation}
Then \(Z(t)<B\) on \([t_*,T]\), and consequently
\[\sup_{t_*\leq s\leq T}\|\partial_2\theta(s)\|_{L^{\infty}}\lesssim BN_0.\]
\end{lemma}

\begin{proof}
At time \(t=t_*\), \eqref{eq:low-auto} and \eqref{eq:smooth-tail} guarantee
\(Z(t_*)\leq B/2\). Each map \(t\mapsto\|g_V(t)\|_{L^{\infty}}\) is continuous
because \(\theta\in C([0,T];H^2)\subset C([0,T];L^\infty)\). According to
\eqref{eq:smooth-tail}, one has
\[
 0\leq Z(t)-\max_{V\leq J}\|g_V(t)\|_{L^{\infty}}
 \leq\sup_{V>J}\|g_V(t)\|_{L^{\infty}}
 \leq CJ^{-2}\sup_{t_*\leq s\leq T}\|\theta(s)\|_{H^6}
 \xrightarrow[J\to\infty]{}0
\]
uniformly in \(t\). Consequently, \(Z\) is a uniform limit of continuous
functions and hence continuous.

If \(Z\) reached the value \(B\), there would be a first time \(t\)
with \(Z(t)=B\). Then \(Z\leq B\) on \([t_*,t]\) and
\eqref{eq:assumption} gives \(B=Z(t)\leq B/2\), which is a contradiction.
Thus \(Z<B\), and \eqref{eq:vert-derivative} with
\eqref{eq:sum-weights-R} implies
\[\|\partial_2\theta\|_{L^{\infty}}\lesssim B\sum_VV/w_V\leq3BN_0.\]
This completes the proof.
\end{proof}

Only the value \(\|\theta(t_*)\|_{H^6}\) enters the choice of \(N_0\).
By \eqref{eq:low-auto}, the implication \eqref{eq:assumption} reduces
to the high bands:
\[
 \sup_{t_*\leq s\leq t}Z(s)\leq B
 \quad\Longrightarrow\quad
 \sup_{N>N_0}\ \sup_{x_0\in\mathbb R^2}|g_N(t,x_0)|\leq B/2 .
\]
From now until the end of Section~\ref{sec:end} we assume
\begin{equation}\label{astkye168}
\sup_{t_*\leq s\leq t}Z(s)\leq B,
 \end{equation}
and fix \(N>N_0\), \(t\) and
\(x_0\). The scale \(V\) remains arbitrary.

\subsection{Approximating one value by a positive average}

Let \(K_N\) be the smallest dyadic number with
\begin{equation}\label{eq:resolution}
 K_N^{(2a-1)/2}\geq N^3 ,\qquad\text{such that}\qquad
 N^{6/(2a-1)}\leq K_N<2N^{6/(2a-1)} .
\end{equation}
Since \(0<2a-1<1\), this gives
\[
 K_N>N,\qquad N^2 K_N^{-(2a-1)/2}\leq N^{-1},\qquad
 \log(NK_N)\leq\log 2+\Big(1+\frac6{2a-1}\Big)\log N .
\]
We split
 \[g_N=Q_{\leq K_N}g_N+(I-Q_{\leq K_N})g_N.\]

\begin{lemma}\label{lem:horizontal-tail}
For $K_N$ given by \eqref{eq:resolution}, we have
\begin{equation}\label{eq:horizontal-tail}
 \|(I-Q_{\leq K_N})g_N(t)\|_{L^{\infty}}\leq CN^{-1}.
\end{equation}
\end{lemma}

\begin{proof}
Let \(r=4/(2a-1)>4\). A direct computation shows that
\[
\|u\theta\|_{L^{r}}\leq C_r\|\theta\|_{L^{r}}\|\theta\|_{L^{\infty}}
\leq C_r\|\theta\|_{L^{2}}^{2/r}\|\theta\|_{L^{\infty}}^{2-2/r}
\leq C_r M^2 .
\]
Let \(K>K_N\), which gives \(K>N\).
Using \eqref{eq:cutoffs} and Bernstein's inequality (\cite[Lemma 2.1]{BCD}), we have
\begin{align*}
\|Q_KP_N\nabla\cdot(u\theta)\|_{L^{\infty}}
 &\lesssim
 \|Q_KP_N\partial_{1}(u_{1}\theta)\|_{L^{\infty}}
 +\|Q_KP_N\partial_{2}(u_{2}\theta)\|_{L^{\infty}}
 \nonumber\\&\lesssim
  K^{1+1/r}N^{1/r}\|u\theta\|_{L^{r}}+N^{1+1/r}K^{1/r}\|u\theta\|_{L^{r}}
  \nonumber\\&\lesssim
  K^{1+2/r} \|u\theta\|_{L^{r}}
  \nonumber\\&
  \lesssim M^2 K^{1+2/r}.
\end{align*}
Similar to \cite[Lemma 2.4]{BCD}, we conclude
\begin{align*}
 \|e^{- \mathcal D t}Q_K f\|_{L^{\infty}}
 &=
 \|e^{- \mu\Lambda_1^{2a}t}e^{- \nu\Lambda_2^{2b}t}Q_K f\|_{L^{\infty}}\\
 &\leq C e^{-c\mu  K^{2a}t}
           \|e^{- \nu\Lambda_2^{2b}t}Q_K f\|_{L^{\infty}}\\
 &
 \leq Ce^{-c\mu  K^{2a}t}\|Q_K f\|_{L^{\infty}},
\end{align*}
where in the last line we have used the fact
\[\|e^{-\nu\Lambda_2^{2b}t}g\|_{L^{\infty}}\leq \|g\|_{L^{\infty}}.\]
It follows from Duhamel's formula that
\[
Q_KP_N\theta(t)=e^{-(t-t_*)\mathcal D}Q_KP_N\theta(t_*)-
\int_{t_*}^t e^{-(t-s)\mathcal D}
Q_KP_N\nabla\cdot(u\theta)(s)\,ds.
\]
By Bernstein's inequality,
\[
 \|Q_KP_N\theta(t_*)\|_{L^{\infty}}
 \lesssim (KN)^{1/2}\|Q_KP_N\theta(t_*)\|_{L^{2}}
 \lesssim (KN)^{1/2}K^{-3}\|\theta(t_*)\|_{H^3}\lesssim K^{-2}.
\]
For the integral, we have
\[
 K^{1+2/r}\int_{t_*}^t e^{-c\mu(t-s)K^{2a}}\,ds
 \leq\frac{K^{1+2/r-2a}}{c\mu}
 \lesssim K^{-(2a-1)/2}.
\]
Therefore, we obtain
\[\|Q_KP_N\theta(t)\|_{L^{\infty}}\lesssim K^{-2}+K^{-(2a-1)/2}.\]
Noticing \(w_N\leq2N^2\) and \(K^{-2}\leq K^{-(2a-1)/2}\), we derive
\begin{align*}
\|(I-Q_{\leq K_N})g_N(t)\|_{L^{\infty}}
 &\leq w_N\sum_{K>K_N}\|Q_KP_N\theta(t)\|_{L^{\infty}}\\
 &\lesssim N^2\sum_{K>K_N}K^{-(2a-1)/2}\\
 &\lesssim N^2K_N^{-(2a-1)/2}\\&\leq CN^{-1}.
\end{align*}
This concludes \eqref{eq:horizontal-tail}.
\end{proof}

Now we choose a nonnegative smooth function \(\psi\) satisfying
\begin{equation}\label{eq:terminal}
\supp\psi\subset
  \{x: |x-x_0|\leq (NK_N)^{-1}\},\qquad
  \|\psi\|_{L^{\infty}}\leq C(NK_N)^2,\quad \int_{\mathbb{R}^{2}}\psi(x)\,dx=1.
\end{equation}

With this choice of $\psi$, we obtain the following pointwise estimate.
\begin{lemma}\label{lem:point} Let $\psi$ be given by \eqref{eq:terminal}. Then
\begin{equation}\label{eq:point-reduction}
 |g_N(t,x_0)|\leq |\langle\psi,g_N(t)\rangle|+C N^{-1}.
\end{equation}
\end{lemma}

\begin{proof}
By Bernstein's inequality,
and \(\|g_N(t)\|_{L^{\infty}}\leq B\), one has
\begin{align*}
\|\nabla Q_{\leq K_N}g_N(t)\|_{L^{\infty}}&\leq \|\partial_{1}Q_{\leq K_N}g_N(t)\|_{L^{\infty}}+\|\partial_{2}Q_{\leq K_N}g_N(t)\|_{L^{\infty}}
   \\&\lesssim (K_N+N)\|g_N(t)\|_{L^{\infty}}\\&\lesssim K_NB .
\end{align*}
Thanks to the mean value theorem, we obtain
\begin{align*}
|Q_{\leq K_N}g_N(t,x_0)-\langle\psi,Q_{\leq K_N}g_N(t)\rangle|
 &\leq \|\nabla Q_{\leq K_N}g_N(t)\|_{L^{\infty}}\int |x-x_0|\psi(x)\,dx
 \\&\lesssim K_NB\,(NK_N)^{-1}\\&=B/N.
\end{align*}
By Lemma~\ref{lem:horizontal-tail} and
\(\|\psi\|_{L^1}=1\), we have
\[
\begin{aligned}
 |(I-Q_{\leq K_N})g_N(t,x_0)|
+\left|\left\langle\psi,
(I-Q_{\leq K_N})g_N(t)\right\rangle\right| \leq
2\|(I-Q_{\leq K_N})g_N(t)\|_{L^\infty}
\lesssim N^{-1}.
\end{aligned}
\]
Combining this estimate with the preceding low-frequency
estimate, we obtain
\[
\begin{aligned}
|g_N(t,x_0)-\langle\psi,g_N(t)\rangle|
&\leq
\left|Q_{\leq K_N}g_N(t,x_0)
-\langle\psi,Q_{\leq K_N}g_N(t)\rangle\right|\\
&\quad+|(I-Q_{\leq K_N})g_N(t,x_0)| +\left|\langle\psi,
(I-Q_{\leq K_N})g_N(t)\rangle\right|\\
&\lesssim N^{-1}.
\end{aligned}
\]
Consequently,
\[
|g_N(t,x_0)|
\leq |\langle\psi,g_N(t)\rangle|+CN^{-1},
\]
which proves \eqref{eq:point-reduction}.
\end{proof}

\section{Two identities for the same adjoint solution}\label{sec:adjoint}

We keep \(N>N_0\), \(t\) and \(x_0\) fixed and use the duality
argument of Kiselev and Nazarov \cite[Lemma 2.3]{KN} with the terminal
density $\psi$ given by \eqref{eq:terminal}.

\subsection{The adjoint equation}

We work on the last part of \([t_*,t]\), of length at most
\begin{equation}\label{eq:time-scale}
T_N=N^{-2b}(1+\log N)^2,\qquad t_-=\max(t_*,t-T_N).
\end{equation}
We require \(N_0\) to be sufficiently large so that \(T_N\leq1\) for all
\(N>N_0\). Note the identity
\begin{equation}\label{eq:TN-identity}
 N^{-b}T_N^{-1/2}\sqrt{1+\log N}=(1+\log N)^{-1/2}.
\end{equation}

The following lemma establishes the existence and key properties of
a solution to the backward adjoint problem.
\begin{lemma}\label{lem:positive-test}
For \(\psi\) given by \eqref{eq:terminal}, the problem
\begin{equation}\label{eq:adjoint}
-\partial_s p-u\cdot\nabla p+\mathcal Dp=0,\qquad
p(t)=\psi,\qquad t_-\leq s\leq t
\end{equation}
has a smooth solution satisfying
\begin{equation}\label{eq:adjoint-mass}
p\geq0,\qquad \int_{\mathbb R^2}p(s,x)\,dx=1,\qquad
\|p(s)\|_{L^{\infty}}\leq C(NK_N)^2 ,
\end{equation}
and
\begin{equation}\label{eq:entropy}
\int_{t_-}^t
 \big(\mu\|\Lambda_1^a\sqrt p\|_{L^{2}}^2+
      \nu\|\Lambda_2^b\sqrt p\|_{L^{2}}^2\big)\,ds
 \leq C(1+\log N),
\end{equation}
where the constants are independent of all derivative norms of \(u\).
\end{lemma}
\begin{proof}
For a smooth velocity field $u$, the existence of a smooth solution
to the backward adjoint equation follows from the standard
well-posedness theory for linear parabolic equations. In what
follows, we only establish the a priori estimates for this solution.
We first reverse the time variable by setting
\[
\tau=t-s,\qquad q(\tau,x)=p(t-\tau,x),
\qquad \widetilde u(\tau,x)=-u(t-\tau,x).
\]
Then \(q\) satisfies
\begin{equation}\label{eq:forward-adjoint}
\partial_\tau q+\widetilde u\cdot\nabla q+\mathcal Dq=0,
\qquad q(0,x)=\psi(x),
\end{equation}
where
\[
\mathcal D=\mu\Lambda_1^{2a}+\nu\Lambda_2^{2b}.
\]
Since \(\nabla\cdot\widetilde u=0\), the maximum principle and
the mass conservation property yield
\[
q(\tau,x)\geq0,\qquad
\int_{\mathbb R^2}q(\tau,x)\,dx=1,
\]
and
\[
\|q(\tau)\|_{L^\infty}
\leq \|\psi\|_{L^\infty}
\leq C(NK_N)^2.
\]
In particular,
\begin{equation}\label{eq:adjoint-L2}
\|q(\tau)\|_{L^2}
\leq \|q(\tau)\|_{L^1}^{1/2}
      \|q(\tau)\|_{L^\infty}^{1/2}
\leq CNK_N.
\end{equation}

We next establish a weighted moment estimate. To this end, we define
\[
\varphi(x)=\langle x-x_0\rangle^b,
\qquad
\langle x\rangle=(1+|x|^2)^{1/2}.
\]
Recall that \(0<b\leq a<1\). For \(0<s<1\),
the one-dimensional fractional Laplacian in the
\(e_j\)-direction admits the symmetric difference
representation
\[
\Lambda_j^{2s}\varphi(x)
=c_s\int_{\mathbb R}
\frac{2\varphi(x)-\varphi(x+ye_j)-\varphi(x-ye_j)}
{|y|^{1+2s}}\,dy.
\]
Moreover, the estimates
\[
|\varphi(x+ye_j)-\varphi(x)|
\leq C|y|^b
\]
and
\[
|\varphi(x+ye_j)+\varphi(x-ye_j)-2\varphi(x)|
\leq C\min\{|y|^2,|y|^b\}
\]
imply that
\[
\|\mathcal D\varphi\|_{L^\infty}\leq C.
\]
Testing \eqref{eq:forward-adjoint} against \(\varphi\), we obtain
\[
\begin{aligned}
\frac{d}{d\tau}\int_{\mathbb R^2}q\varphi\,dx
&=\int_{\mathbb R^2}q\widetilde u\cdot\nabla\varphi\,dx
  -\int_{\mathbb R^2}q\mathcal D\varphi\,dx\\
&\leq C\|\widetilde u\|_{L^2}\|q\|_{L^2}+C,
\end{aligned}
\]
where we have used the uniform boundedness of
\(\nabla\varphi\) and the mass conservation of \(q\).
Consequently, if
\[
\sup_{0\leq \tau\leq t-t_-}
\|\widetilde u(\tau)\|_{L^2}\leq CM,
\]
and the terminal function satisfies
\[
\int_{\mathbb R^2}\psi(x)\langle x-x_0\rangle^b\,dx\leq C,
\]
then, by \eqref{eq:adjoint-L2}, we derive
\begin{equation}\label{eq:adjoint-moment}
\sup_{0\leq\tau\leq t-t_-}
\int_{\mathbb R^2}q(\tau,x)
\langle x-x_0\rangle^b\,dx
\leq C\bigl[1+T_N(1+MNK_N)\bigr].
\end{equation}

We now derive the entropy inequality. We define
\[
H(\tau)=\int_{\mathbb R^2}q(\tau,x)\log q(\tau,x)\,dx.
\]
Multiplying \eqref{eq:forward-adjoint} by \(1+\log q\)
and integrating over \(\mathbb R^2\), the transport term vanishes
because \(\nabla\cdot\widetilde u=0\). By the symmetric
difference representation of the fractional Laplacians, we have
\[
\begin{aligned}
-\frac{d}{d\tau}H(\tau)
={}&c_a\mu\int_{\mathbb R^2}\int_{\mathbb R}
\frac{
(q(\tau,x+ye_1)-q(\tau,x))
(\log q(\tau,x+ye_1)-\log q(\tau,x))
}{|y|^{1+2a}}\,dy\,dx\\
&+c_b\nu\int_{\mathbb R^2}\int_{\mathbb R}
\frac{
(q(\tau,x+ye_2)-q(\tau,x))
(\log q(\tau,x+ye_2)-\log q(\tau,x))
}{|y|^{1+2b}}\,dy\,dx.
\end{aligned}
\]
Using the elementary inequality
\[
(A-B)(\log A-\log B)
\geq 4(\sqrt A-\sqrt B)^2,
\qquad A,B>0,
\]
and the difference-quotient characterization of fractional
Sobolev seminorms, we obtain
\begin{equation}\label{eq:entropy-dissipation}
-\frac{d}{d\tau}H(\tau)
\geq c\left(
\mu\|\Lambda_1^a\sqrt q\|_{L^2}^2
+\nu\|\Lambda_2^b\sqrt q\|_{L^2}^2
\right).
\end{equation}
It remains to bound the entropy from below. Let
\[
\Pi(x)=\frac{1}{\pi\langle x-x_0\rangle^4}.
\]
Since \(\|\Pi\|_{L^{1}}=\|q\|_{L^{1}}=1\), we claim
\[
\int_{\mathbb R^2}q\log\frac{q}{\Pi}\,dx\geq0.
\]
Indeed, recall the elementary inequality
\[
\log z\le z-1,\qquad z>0.
\]
Taking \(z=\Pi(x)/q(x)\), we obtain
\[
\log\frac{\Pi(x)}{q(x)}
\le \frac{\Pi(x)}{q(x)}-1.
\]
Multiplying both sides by \(-q(x)\) yields
\[
q(x)\log\frac{q(x)}{\Pi(x)}
\ge q(x)-\Pi(x).
\]
Integrating over \(\mathbb R^2\), it follows that
\[
\begin{aligned}
\int_{\mathbb R^2}q(x)\log\frac{q(x)}{\Pi(x)}\,dx
&\ge \int_{\mathbb R^2}\bigl(q(x)-\Pi(x)\bigr)\,dx\\
&=\int_{\mathbb R^2}q(x)\,dx
-\int_{\mathbb R^2}\Pi(x)\,dx\\
&=1-1=0.
\end{aligned}
\]
Therefore, we obtain
\[
\begin{aligned}
H(\tau)
&\geq \int_{\mathbb R^2}q\log\Pi\,dx\\
&=-\log\pi
 -4\int_{\mathbb R^2}q\log\langle x-x_0\rangle\,dx\\
&=-\log\pi
 -\frac4b\int_{\mathbb R^2}q\log\varphi\,dx\\
&\geq -\log\pi
 -\frac4b\log\left(
 \int_{\mathbb R^2}q\varphi\,dx
 \right),
\end{aligned}
\]
where the last inequality follows from Jensen's inequality.
Combining this with \eqref{eq:adjoint-moment} implies
\begin{equation}\label{eq:entropy-lower}
H(\tau)\geq
-C-C\log\bigl[1+T_N(1+MNK_N)\bigr].
\end{equation}
On the other hand, since \(\|\psi\|_{L^{1}}=1\), it yields
\[
H(0)=\int_{\mathbb R^2}\psi\log\psi\,dx
\leq\log\|\psi\|_{L^\infty}
\leq C\log(NK_N).
\]
Integrating \eqref{eq:entropy-dissipation} in time and using
\eqref{eq:entropy-lower}, we conclude that
\[
\begin{aligned}
 \int_0^{t-t_-}
\left(
\mu\|\Lambda_1^a\sqrt q\|_{L^2}^2
+\nu\|\Lambda_2^b\sqrt q\|_{L^2}^2
\right)\,d\tau \leq C\left[
1+\log(NK_N)
+\log\bigl(1+T_N(1+MNK_N)\bigr)
\right].
\end{aligned}
\]
Under the choices of \(K_N\) and \(T_N\) in
\eqref{eq:resolution}, the right-hand side is bounded by
\(C(1+\log N)\). Returning to the original time variable,
we obtain
\[
\int_{t_-}^{t}
\left(
\mu\|\Lambda_1^a\sqrt p\|_{L^2}^2
+\nu\|\Lambda_2^b\sqrt p\|_{L^2}^2
\right)\,ds
\leq C(1+\log N).
\]
This completes the proof of the lemma.
\end{proof}

\subsection{First identity and the value at an earlier time}

By means of \eqref{eq:adjoint}, for every smooth function \(f(s,x)\), we have
\begin{equation}\label{eq:pairing}
\frac{d}{ds}\langle p,f\rangle
 =\langle -u\cdot\nabla p+\mathcal D p,f\rangle
       +\langle p,\partial_s f\rangle
 =\langle p,(\partial_s+u\cdot\nabla+\mathcal D)f\rangle .
\end{equation}
Applying \(P_V\) to the equation \eqref{eq:sqg},
and using that \(w_V\) is constant and \(P_V\) commutes with
\(\partial_s\) and \(\mathcal D\), we show
\begin{equation}\label{eq:commutator-source}
(\partial_s+u\cdot\nabla+\mathcal D)g_V
=w_V\big(u\cdot\nabla P_V\theta-P_V(u\cdot\nabla\theta)\big)
=w_V[u\cdot\nabla,P_V]\theta\triangleq F_V .
\end{equation}
For \(V=N\), the identity \eqref{eq:pairing} becomes
\(\frac{d}{ds}\langle p,g_N\rangle=\langle p,F_N\rangle\). Integrating
from \(s\in[t_-,t]\) to \(t\) gives
\begin{equation}\label{eq:first-pairing}
\langle\psi,g_N(t)\rangle
  =\langle p(s),g_N(s)\rangle+
     \int_s^t\langle p(\sigma),F_N(\sigma)\rangle\,d\sigma.
\end{equation}
We first estimate the first term on the right-hand side of \eqref{eq:first-pairing}.

\smallskip
\noindent\emph{Case \(t-t_*<T_N\).} Then \(t_-=t_*\) and we take \(s=t_*\).
Since \(\|p(t_*)\|_{L^{1}}=1\), \eqref{eq:smooth-tail} implies
\[
|\langle p(t_*),g_N(t_*)\rangle|
\leq\|g_N(t_*)\|_{L^{\infty}}
\lesssim N^{-2}\|\theta(t_*)\|_{H^6} \leq \frac{C}{N}.
\]

\smallskip
\noindent\emph{Case \(t-t_*\geq T_N\).} Then \(t_-=t-T_N\), and we average
\eqref{eq:first-pairing} over \(s\in[t_-,t]\). For fixed \(s\), let
\(\eta\) be the low vertical frequency part of \(\sqrt{p(s)}\),
\[
 \eta=\sum_{V\leq N/16}P_V\sqrt{p(s)},\qquad
 \widehat\eta(\xi)=\chi(16\xi_2/N)\widehat{\sqrt{p(s)}}(\xi).
\]

\begin{lemma}\label{lem:vertical-square}
For every \(s\in[t_-,t]\), we have
\begin{align}\label{eq:vertical-square}
|\langle p(s),g_N(s)\rangle|\lesssim B N^{-b}\|\Lambda_2^b\sqrt{p(s)}\|_{L^{2}} .
\end{align}
\end{lemma}

\begin{proof}
Since \(\chi(16\xi_2/N)\) vanishes for
\(|\xi_2|>N/8\) and \(\widehat{\eta^2}=(2\pi)^{-2}\widehat\eta*\widehat\eta\), we get
\[
 \supp_{\xi_2}\widehat{\eta^2}\subset\{|\xi_2|\leq N/4\},\qquad
 \supp_{\xi_2}\widehat{g_N}\subset\{N/2\leq|\xi_2|\leq2N\},
\]
which together with Parseval's theorem implies
\begin{align}\label{eq:eqdey011}
\int_{\mathbb R^2}\eta^2g_N\,dx=0.
\end{align}
By \eqref{eq:adjoint-mass} and Plancherel's theorem
\[\|\eta\|_{L^{2}}\leq\|\sqrt p\|_{L^{2}}=1.\]
Since \(1-\chi(16\xi_2/N)\) vanishes
for \(|\xi_2|\leq N/16\) and lies in \([0,1]\), we thus have
\[|1-\chi(16\xi_2/N)|\leq(16|\xi_2|/N)^b,\]
which yields
\begin{align}\label{eq:ascvny78}
\|\sqrt p-\eta\|_{L^{2}}^2
 =\frac{1}{(2\pi)^2}\int_{\mathbb R^2}
      |1-\chi(16\xi_2/N)|^2|\widehat{\sqrt p}(\xi)|^2\,d\xi
 \leq (16/N)^{2b}\|\Lambda_2^b\sqrt p\|_{L^{2}}^2 .
\end{align}
Using \eqref{eq:eqdey011} and
\(\|g_N\|_{L^{\infty}}\leq B\), we obtain
\begin{align*}
|\langle p,g_N\rangle|
 &=\Big|\int_{\mathbb R^2}(\sqrt p-\eta)(\sqrt p+\eta)g_N\,dx\Big|\\
 &\leq B\,\|\sqrt p-\eta\|_{L^{2}}
                         \big(\|\sqrt p\|_{L^{2}}+\|\eta\|_{L^{2}}\big)
 \\
 &\leq 2\cdot16^bBN^{-b}\|\Lambda_2^b\sqrt p\|_{L^{2}} .
\end{align*}
Therefore, we complete the proof of the lemma.
\end{proof}

It follows from \eqref{eq:vertical-square},
\eqref{eq:entropy} and \eqref{eq:TN-identity} that
\begin{equation*}
\frac{1}{T_N}\int_{t_-}^t|\langle p(s),g_N(s)\rangle|\,ds
 \lesssim \frac{BN^{-b}}{\sqrt{T_N}}
     \left(\int_{t_-}^t\|\Lambda_2^b\sqrt p\|_{L^{2}}^2\,ds\right)^{1/2}
 \lesssim \frac{B}{\sqrt{1+\log N}} .
\end{equation*}
Regarding the integral in \eqref{eq:first-pairing}, Fubini's theorem implies
\[
 \frac{1}{T_N}\int_{t_-}^t\int_s^t
       |\langle p(\sigma),F_N(\sigma)\rangle|\,d\sigma\,ds
 =\int_{t_-}^t\frac{\sigma-t_-}{T_N}
       |\langle p(\sigma),F_N(\sigma)\rangle|\,d\sigma
 \leq\int_{t_-}^t|\langle p(\sigma),F_N(\sigma)\rangle|\,d\sigma .
\]
Therefore, in the case \(t-t_*\geq T_N\), we have
\[
\begin{aligned}
|\langle\psi,g_N(t)\rangle|
&\leq
\frac1{T_N}
\int_{t_-}^t
|\langle p(s),g_N(s)\rangle|\,ds +\frac1{T_N}
\int_{t_-}^t\int_s^t
|\langle p(\sigma),F_N(\sigma)\rangle|
\,d\sigma\,ds\\ &\leq
\frac{CB}{\sqrt{1+\log N}}
          +\int_{t_-}^t|\langle p(\sigma),F_N(\sigma)\rangle|\,d\sigma.
\end{aligned}
\]
Combining Lemma~\ref{lem:point} and \eqref{eq:first-pairing}, we obtain
\begin{equation}\label{eq:output-reduction}
 |g_N(t,x_0)|
 \leq \frac{C}{N}+\frac{CB}{\sqrt{1+\log N}}
          +\int_{t_-}^t|\langle p(\sigma),F_N(\sigma)\rangle|\,d\sigma.
\end{equation}

\subsection{Second identity and the horizontal differences}

For a function \(f\), we write \(\delta_y f(x)=f(x+ye_1)-f(x)\) and
\[
d[f](x)=c_a\int_{\mathbb R}\frac{|\delta_y f(x)|^2}{|y|^{1+2a}}\,dy .
\]

\begin{lemma}\label{lem:square-density}
For $a\in(0,1)$, the following identity holds:
\begin{equation*}
2f\Lambda_1^{2a}f-\Lambda_1^{2a}(f^2)=d[f],\qquad
\int_{\mathbb R^{2}} d[f]\,dx=2\|\Lambda_1^a f\|_{L^{2}}^2.
\end{equation*}
The analogous vertical identity holds with
\(c_b\), \(e_2\) and \(\Lambda_2^{2b}\).
\end{lemma}

\begin{proof}
This is the directional form of the pointwise identity in
\cite[proof of Theorem 2.5]{ConstantinVicol}. The proof is standard and is omitted.
\end{proof}

Since \((\partial_s+u\cdot\nabla)g_V^2=2g_V(\partial_s+u\cdot\nabla)g_V\)
and, by Lemma~\ref{lem:square-density},
\(\mathcal D(g_V^2)=2g_V\mathcal Dg_V-\mu d[g_V]-\nu d_2[g_V]\) with a
nonnegative vertical density \(d_2[g_V]\), we deduce from
\eqref{eq:commutator-source} that
\begin{equation}\label{eq:square}
(\partial_s+u\cdot\nabla+\mathcal D)(g_V^2)+\mu d[g_V]
 \leq 2g_V(\partial_s+u\cdot\nabla+\mathcal D)g_V
 =2g_V F_V .
\end{equation}
Moreover, one has
\[\frac{d}{ds}\langle p,g_V^2\rangle+\mu\langle p,d[g_V]\rangle
\leq 2\langle p,g_V F_V\rangle.\]
 Because
\(P_Vf(x)=\int_{\mathbb R} k_V(y)f(x-ye_2)\,dy\) involves vertical shifts, we
instead pair with a vertical average of the square.
To this end, for real \(L\geq1\), we denote
\[
 \Phi_L(y)=\frac{c_\Phi L}{(1+L^2 y^2)^4},\qquad
 \int_{\mathbb R}\Phi_L(y)\,dy=1,\qquad
 A_L f(x)=\int_{\mathbb R}\Phi_L(y)f(x-ye_2)\,dy.
\]
Since \(A_L\) is a vertical Fourier multiplier, we have \([\partial_s+\mathcal D,A_L]=0\),
and hence
\[
(\partial_s+u\cdot\nabla+\mathcal D)A_L(g_V^2)
= A_L\big((\partial_s+u\cdot\nabla+\mathcal D)g_V^2\big)
 +[u\cdot\nabla,A_L]g_V^2 .
\]
Since \(A_L\) preserves nonnegativity and \(p\geq0\), we conclude from \eqref{eq:square} and \eqref{eq:pairing} that
\[
\frac{d}{ds}\langle p,A_L(g_V^2)\rangle+
 \mu\langle p,A_L d[g_V]\rangle
 \leq 2\langle p,A_L(g_VF_V)\rangle
 +\langle p,[u\cdot\nabla,A_L]g_V^2\rangle .
\]
We integrate the above inequality over \([t_-,t]\). Keeping in mind \(0\leq A_L(g_V^2)\leq B^2\) and \(\|p\|_{L^{1}}=1\), it gives
\[\langle p(t_-),A_L(g_V^2(t_-))\rangle-
\langle p(t),A_L(g_V^2(t))\rangle\leq B^2,\]
 and therefore
\begin{equation}\label{eq:energy-reduction}
\mu\int_{t_-}^t\langle p,A_Ld[g_V]\rangle\,ds
\leq B^2
+2\int_{t_-}^t|\langle p,A_L(g_VF_V)\rangle|\,ds
+\int_{t_-}^t|\langle p,[u\cdot\nabla,A_L]g_V^2\rangle|\,ds .
\end{equation}
For the adjoint solution \(p\) fixed above, we denote
\begin{equation*}
Y\triangleq\sup_{\substack{V\ {\rm dyadic}\\L\geq1\ {\rm real}}}
  \int_{t_-}^t\langle p,A_L d[g_V]\rangle\,ds,
\end{equation*}
where \(V\) and \(L\) do not depend on \(s\).

\subsection{The three transport terms}

The right-hand sides of \eqref{eq:output-reduction} and
\eqref{eq:energy-reduction} contain three transport terms, which we
estimate together.

\begin{lemma}\label{lem:source}
Assume \eqref{astkye168} and let \(K_0=N^{b/a}\).
For all sufficiently large \(N>N_0\), every dyadic \(V\) and every
real \(L\geq1\),
\begin{equation}\label{eq:source}
\begin{aligned}
&\int_{t_-}^t\big(|\langle p,F_V\rangle|
    +|\langle p,A_L(g_VF_V)\rangle|
 +|\langle p,[u\cdot\nabla,A_L]g_V^2\rangle|\big)\,ds\\
 &\leq C(1+\log N)^3
    \big[T_N K_0+K_0^{1-2a}(Y+1+\log N)\big],
\end{aligned}
\end{equation}
where the constant and the threshold for \(N\) are independent of
\(V,L,x_0,t,T,N_0\).
\end{lemma}

Since the proof of Lemma~\ref{lem:source} is rather lengthy, we defer it to Sections~\ref{sec:product} and~\ref{sec:source}.

\section{How two horizontal differences arise}\label{sec:product}

\subsection{One block gives one difference}

We consider \(Q_K g_R\) with \(K>1\). Its
horizontal kernel \(q_K\) satisfies
 \[\int_{\mathbb R } q_K(y)\,dy=0,\qquad
 |q_K(y)|\lesssim\Phi_K(y).\]
To justify the pointwise kernel bound, we recall that
\begin{equation}\label{eq:def981}
\chi_K(\xi)=\chi(\xi/K)-\chi(2\xi/K).
\end{equation}
Letting \(m(\xi)=\chi(\xi)-\chi(2\xi)\) and \(q=\mathcal F^{-1}m\), we thus have
\[
q_K(y)=Kq(Ky).
\]
Since \(m\in C_c^\infty(\mathbb R)\), \(q\) is a Schwartz function, which gives
\[
|q(z)|\leq C(1+|z|)^{-8}
\leq C(1+z^2)^{-4}.
\]
Consequently,
\[
|q_K(y)|
\leq CK(1+K^2y^2)^{-4}
\leq C\Phi_K(y),
\]
where the constant is independent of \(K\). Moreover, since \(m(0)=0\), we have
\[
\int_{\mathbb R}q_K(y)\,dy=0,
\]
which implies
\[Q_K g_R(x)
 =\int_{\mathbb R} q_K(y)\big(g_R(x-ye_1)-g_R(x)\big)\,dy.\]
Hence, Young's inequality gives
\begin{align*}
|Q_K g_R(x)|^2
 &\lesssim\int_{\mathbb R}\Phi_K(y)|\delta_{-y}g_R(x)|^2\,dy
 \lesssim K^{-2a}d[g_R](x),
\end{align*}
where in the last step we have used
\begin{equation}\label{eq:kernel-diff}
K^{2a}\Phi_K(y)=c_\Phi|y|^{-1-2a}\,
(K|y|)^{1+2a}(1+K^2y^2)^{-4}\lesssim|y|^{-1-2a}.
\end{equation}

\smallskip
\noindent\emph{Rectangular multipliers.}
We need the same bound for more general blocks
\(\widehat h=m\,\widehat{g_R}\), where the smooth function \(m\) satisfies
\[
 \supp_{\xi_1}m\subset\supp\chi_K,\qquad
 \supp_{\xi_2}m\subset
 \begin{cases}
 \{R/4\leq|\xi_2|\leq4R\},&R>1,\\
 [-4,4],&R=1 .
 \end{cases}
\]
We call that \(h\) has \emph{size} at most \(E\), written
\(\size(h)\lesssim E\), if
\begin{equation}\label{eq:symbol-size}
\max_{0\leq i,j\leq8}
\left\|\partial_{z_1}^i\partial_{z_2}^j
           [m(Kz_1,Rz_2)]\right\|_{L^{\infty}}\leq C E .
\end{equation}
Thus, we show that \(\size(Q_Kg_R)\lesssim1\),
\(\size(\partial_1Q_Kg_R)\lesssim K\) and
\(\size(\partial_2Q_Kg_R)\lesssim R\). To verify these bounds, we recall \eqref{eq:def981} with \(\xi=Kz_1\) that
\[
\chi_K(Kz_1)=\chi(z_1)-\chi(2z_1).
\]
Since \(\chi\in C_c^\infty(\mathbb R)\), all derivatives of this rescaled multiplier are uniformly bounded, independently of \(K\). Moreover, the multiplier is independent of \(z_2\). Consequently, we have $\size(Q_Kg_R)\lesssim1$.

For the horizontal derivative, the corresponding rescaled multiplier is \[iKz_1[\chi(z_1)-\chi(2z_1)].\]
Since the rescaled horizontal support is contained in a fixed compact set, the factor \(z_1\) and all its products with derivatives of the cutoff are uniformly bounded. By Leibniz's rule, we obtain
\[
\max_{0\leq i,j\leq8}
\left\|
\partial_{z_1}^i\partial_{z_2}^j
\left\{iKz_1[\chi(z_1)-\chi(2z_1)]\right\}
\right\|_{L^{\infty}}
\lesssim K,
\]
which gives $\size(\partial_1Q_Kg_R)\lesssim K$.

Similarly, the rescaled multiplier associated with the vertical derivative is
\[
iRz_2[\chi(z_1)-\chi(2z_1)].
\]
The normalized vertical support satisfies \(|z_2|\leq4\), including the lowest vertical block. Hence, again by Leibniz's rule,
\[
\max_{0\leq i,j\leq8}
\left\|
\partial_{z_1}^i\partial_{z_2}^j
\left\{iRz_2[\chi(z_1)-\chi(2z_1)]\right\}
\right\|_{L^{\infty}}
\lesssim R,
\]
which ensures $\size(\partial_2Q_Kg_R)\lesssim R$.

Finally, we show that the kernel \(k_{K,R}\) of \(m\) satisfies
\begin{equation}\label{eq:rect-kernel}
|k_{K,R}(y)|\lesssim E\Phi_K(y_1)\Phi_R(y_2),\qquad
\|h\|_{L^{\infty}}\leq\|k_{K,R}\|_{L^{1}}\|g_R\|_{L^{\infty}}\lesssim EB .
\end{equation}
Indeed, its convolution kernel is given by
\[
k_{K,R}(y)
=(2\pi)^{-2}\int_{\mathbb R^2}
m(\xi)e^{iy\cdot\xi}\,d\xi.
\]
We set
\[
M_{K,R}(z_1,z_2)=m(Kz_1,Rz_2).
\]
By the change of variables \(\xi_1=Kz_1\) and \(\xi_2=Rz_2\), we have
\begin{equation}\label{eq:rect-kernel-formula}
k_{K,R}(y)
=(2\pi)^{-2}KR
\int_{\mathbb R^2}
M_{K,R}(z)
e^{i(Ky_1z_1+Ry_2z_2)}\,dz.
\end{equation}
By the frequency support assumptions on \(m\), the rescaled symbol \(M_{K,R}\) is supported in a fixed rectangle, independently of \(K\) and \(R\). Moreover, the definition of \(\operatorname{size}(m)\) gives
\[
\max_{0\leq i,j\leq8}
\|\partial_{z_1}^i\partial_{z_2}^jM_{K,R}\|_{L^\infty}
\leq CE.
\]
We use the identities
\[
(1-\partial_{z_1}^2)^4e^{iKy_1z_1}
=(1+K^2y_1^2)^4e^{iKy_1z_1},
\quad
(1-\partial_{z_2}^2)^4e^{iRy_2z_2}
=(1+R^2y_2^2)^4e^{iRy_2z_2}.
\]
Applying these identities to \eqref{eq:rect-kernel-formula} and integrating by parts, we obtain
\[
\begin{aligned}
 (1+K^2y_1^2)^4(1+R^2y_2^2)^4
|k_{K,R}(y)|
& \leq C KR
\int_{\mathbb R^2}
\left|
(1-\partial_{z_1}^2)^4
(1-\partial_{z_2}^2)^4
M_{K,R}(z)
\right|\,dz\\
& \leq C KRE,
\end{aligned}
\]
which guarantees that
\begin{equation*}
|k_{K,R}(y_1,y_2)|
\leq CE\Phi_K(y_1)\Phi_R(y_2).
\end{equation*}
In particular, we have
\[\|k_{K,R}\|_{L^1(\mathbb R^2)}\leq CE,\]
where the constant is independent of \(K\) and \(R\).

With the preparations above, we are now ready to prove the following lemma, which converts the symbol-size bound for $h$
into a pointwise estimate involving the horizontal dissipation.
\begin{lemma}\label{lem:factor}
If \(K>1\) and \(\size(h)\lesssim E\), then
\begin{align}\label{eq:factor}
|h(x)|^2\lesssim E^2K^{-2a} A_Rd[g_R](x).
\end{align}
\end{lemma}

\begin{proof}
Keeping in mind \(m(0,\xi_2)=0\) and taking the partial Fourier transform in \(y_1\), we thus derive
\(\int_{\mathbb R} k_{K,R}(y_1,y_2)\,dy_1=0\) for every \(y_2\), which allows us to show
\[
h(x)=\int_{\mathbb R^2} k_{K,R}(y)\big[g_R(x-y)-g_R(x-y_2e_2)\big]\,dy
    =\int_{\mathbb R^2} k_{K,R}(y)\,\delta_{-y_1}g_R(x-y_2e_2)\,dy .
\]
Young's inequality, \eqref{eq:rect-kernel} and \eqref{eq:kernel-diff} imply
\begin{align*}
|h(x)|^2
&\lesssim E^2\int_{\mathbb R^2}\Phi_K(y_1)\Phi_R(y_2)
 |\delta_{-y_1}g_R(x-y_2e_2)|^2\,dy\\&
\lesssim E^2K^{-2a}\int_{\mathbb R }\Phi_R(y_2)\,d[g_R](x-y_2e_2)\,dy_2 ,
\end{align*}
which yields \eqref{eq:factor}.
\end{proof}

\subsection{The effect of a vertical shift}

For \(L,R\geq1\), we claim
\begin{equation}\label{eq:averages}
\Phi_J*\Phi_R\lesssim\Phi_{\min(J,R)},\qquad
|\Phi'_L|\lesssim L\Phi_L,\qquad |y\Phi'_L(y)|\leq8\Phi_L(y).
\end{equation}
To prove the first bound, we may assume \(J\le R\). If \(|w|\le J^{-1}\), then
\[
(\Phi_J*\Phi_R)(w)
\le \|\Phi_J\|_{L^{\infty}}\|\Phi_R\|_{L^{1}}
\lesssim J\lesssim\Phi_J(w).
\]
If \(|w|>J^{-1}\), split the convolution integral into the regions
\[
|w-z|\ge |w|/2
\quad\text{and}\quad
|w-z|<|w|/2.
\]
On the first region, monotonicity and the explicit formula for \(\Phi_J\) give
\[
\Phi_J(w-z)\lesssim\Phi_J(w).
\]
On the second region, \(|z|>|w|/2\), and hence we have
\[
\begin{aligned}
\int_{|w-z|<|w|/2}
\Phi_J(w-z)\Phi_R(z)\,dz
 \lesssim R^{-7}|w|^{-8} \le J^{-7}|w|^{-8} \lesssim\Phi_J(w).
\end{aligned}
\]
The case \(R\le J\) follows by symmetry. Consequently, we obtain the first bound of \eqref{eq:averages}.
  The derivative bounds follow from
\[
 \frac{|\Phi_L'(y)|}{\Phi_L(y)}
 =\frac{8L^2|y|}{1+L^2y^2}\leq\min\{4L,8/|y|\}
 \qquad(y\ne0).
\]

For \(h\) as in Lemma~\ref{lem:factor}, we show
\begin{align}\label{eq:skugy16}
A_{J}|h|^2(x)\triangleq \int_{\mathbb R}\Phi_J(y)|h(x-ye_2)|^2\,dy
\lesssim E^2K^{-2a}
A_{\min(J,R)}d[g_R](x).
\end{align}
Indeed, applying \eqref{eq:factor} at the translated point \(x-ye_2\), multiplying by \(\Phi_J(y)\), and integrating in \(y\), we obtain
\[
\begin{aligned}
 \int_{\mathbb R}\Phi_J(y)|h(x-ye_2)|^2\,dy \lesssim E^2K^{-2a}
\int_{\mathbb R^2}
\Phi_J(y)\Phi_R(z)
d[g_R](x-(y+z)e_2)\,dy\,dz.
\end{aligned}
\]
Since both kernels and the difference density are nonnegative, by setting \(w=y+z\), we have
\begin{align*}
\int_{\mathbb R^2}
\Phi_J(y)\Phi_R(z)
d[g_R](x-(y+z)e_2)\,dy\,dz&=
\int_{\mathbb R}
(\Phi_J*\Phi_R)(w)
d[g_R](x-we_2)\,dw\\&\lesssim \int_{\mathbb R}
\Phi_{\min(J,R)}(w)
d[g_R](x-we_2)\,dw,
\end{align*}
where we have used \eqref{eq:averages}. Therefore, \eqref{eq:skugy16} holds true.
Since \(p\geq0\), the estimate \eqref{eq:skugy16} implies
\[
\begin{aligned}
\langle p,A_J|h|^2\rangle
&\lesssim E^2K^{-2a}
\langle p,A_{\min(J,R)}d[g_R]\rangle.
\end{aligned}
\]
Integrating in time, we obtain
\[
\begin{aligned}
\int_{t_-}^t\langle p,A_J|h|^2\rangle\,ds
 \lesssim E^2K^{-2a}
\int_{t_-}^t
\langle p,A_{\min(J,R)}d[g_R]\rangle\,ds \leq E^2K^{-2a}Y.
\end{aligned}
\]

\smallskip
\noindent\emph{Two shifts.} For fixed \(J,L\geq1\), we define the
probability measure
\[
 d\omega(y,z)=\Phi_J(y)\Phi_L(z)\,dy\,dz
 \qquad\text{on }\mathbb R^2.
\]
All vertical shifts appearing in Section~\ref{sec:source} are among
\[
 0,\quad y,\quad \tau y,\quad z,\quad z+y,\quad z+\tau y
 \qquad (0\leq\tau\leq1).
\]
A superscript \(\ast\) denotes evaluation at one of these shifts; for
instance \(h^\ast(x)=h(x-(z+\tau y)e_2)\).

The following lemma establishes a uniform estimate for the shifted symbols in terms of the horizontal dissipation.
\begin{lemma}\label{lem:shift}
If \(K>1\) and \(\size(h)\lesssim E\), then for each of the above
shifts, uniformly in \(\tau\in [0,1]\),
\begin{align}\label{eq:shift-bound}
\int_{t_-}^t\!\int_{\mathbb R^2} p(s,x)\int_{\mathbb R^2}|h^\ast(s,x)|^2\,d\omega\,dx\,ds
 \lesssim E^2 K^{-2a}Y .
\end{align}
\end{lemma}

\begin{proof}
For \(0<\tau\leq1\), we first record the rescaling identity associated with the shift \(\tau y\). By setting \(r=\tau y\), we have
\[
\begin{aligned}
\int_{\mathbb R}\Phi_J(y)
 |h(x-\tau ye_2)|^2\,dy
&=\int_{\mathbb R}
 \frac1\tau\Phi_J\left(\frac r\tau\right)
 |h(x-re_2)|^2\,dr.
\end{aligned}
\]
Recalling the definition $\Phi_J$, one gets
\[
\frac1\tau\Phi_J\left(\frac r\tau\right)
=\frac{c_\Phi(J/\tau)}
 {\big(1+(J/\tau)^2r^2\big)^4}
=\Phi_{J/\tau}(r).
\]
Consequently,
\begin{align}\label{eq:asag1}
\int_{\mathbb R}\Phi_J(y)
 |h(x-\tau ye_2)|^2\,dy
=A_{J/\tau}|h|^2(x).
\end{align}

We now estimate the shift \(z+\tau y\). It follows from \eqref{eq:factor} that
\[
\begin{aligned}
|h(x-(z+\tau y)e_2)|^2
\lesssim E^2K^{-2a}
\int_{\mathbb R}\Phi_R(\zeta)
d[g_R](x-(z+\tau y+\zeta)e_2)\,d\zeta.
\end{aligned}
\]
Multiplying by \(\Phi_J(y)\Phi_L(z)\) and integrating in \(y\) and \(z\), we obtain
\[
\begin{aligned}
&\int_{\mathbb R^2}
 |h(x-(z+\tau y)e_2)|^2\,d\omega(y,z)\\
& \lesssim E^2K^{-2a}
\int_{\mathbb R^3}
 \Phi_J(y)\Phi_L(z)\Phi_R(\zeta)
 d[g_R](x-(z+\tau y+\zeta)e_2)
 \,dy\,dz\,d\zeta.
\end{aligned}
\]
Since all the kernels and \(d[g_R]\) are nonnegative, using \eqref{eq:asag1} for the \(y\)-integration and the definitions of \(A_L\) and \(A_R\) for the other two integrations, we have
\[
\int_{\mathbb R^2}
 |h(x-(z+\tau y)e_2)|^2\,d\omega(y,z)\lesssim
E^2K^{-2a}
 A_{\min(L,J/\tau,R)}d[g_R](x).
\]
The remaining shifts are treated in the same manner, as follows. For the shift \(\tau y\), the \(z\)-integration contributes a factor equal to one, and hence
\[
\begin{aligned}
\int_{\mathbb R^2}
 |h(x-\tau ye_2)|^2\,d\omega(y,z)
&=\int_{\mathbb R}
 \Phi_J(y)|h(x-\tau ye_2)|^2\,dy\\
&=A_{J/\tau}|h|^2(x)\\
&\lesssim E^2K^{-2a}
 A_{\min(J/\tau,R)}d[g_R](x).
\end{aligned}
\]
For the shift \(z\), the \(y\)-integration similarly contributes a factor equal to one, which yields
\[
\begin{aligned}
\int_{\mathbb R^2}
 |h(x-ze_2)|^2\,d\omega(y,z)
=A_L|h|^2(x)\lesssim E^2K^{-2a}
 A_{\min(L,R)}d[g_R](x).
\end{aligned}
\]
For the unshifted term, we directly obtain
\[
\begin{aligned}
\int_{\mathbb R^2}|h(x)|^2\,d\omega(y,z)
 =|h(x)|^2\lesssim E^2K^{-2a}A_Rd[g_R](x).
\end{aligned}
\]
We mention that the shifts \(y\) and \(z+y\) follow by taking
\(\tau=1\) in the preceding estimates.
For \(\tau=0\), the shifts \(\tau y\) and
\(z+\tau y\) reduce to \(0\) and \(z\),
respectively, and their estimates follow directly
from the corresponding unshifted estimates.
Thus, no limiting argument as \(\tau\to0\)
is required.

We have consequently shown that, for every shift
\[
\sigma\in\{0,y,\tau y,z,z+y,z+\tau y\},
\]
there exists an effective averaging scale \(\ell\geq1\), independent of time, such that
\begin{align}\label{eq:sfhuy689}
\int_{\mathbb R^2}
 |h(x-\sigma e_2)|^2\,d\omega(y,z)
\lesssim
E^2K^{-2a}A_\ell d[g_R](x).
\end{align}
Indeed, the possible values of \(\ell\) are
\[
R,\quad
\min(J,R),\quad
\min(L,R),\quad
\min(J/\tau,R),\quad
\min(L,J/\tau,R),
\]
with the cases \(\tau=0\) and \(\tau=1\) understood as above.

Finally, multiplying \eqref{eq:sfhuy689} by \(p(s,x)\geq0\) and integrating over \(x\in\mathbb R^2\) as well as \(s\in[t_-,t]\), we obtain
\[
\begin{aligned}
 \int_{t_-}^t\int_{\mathbb R^2}
p(s,x)\int_{\mathbb R^2}
 |h(s,x-\sigma e_2)|^2\,d\omega(y,z)
\,dx\,ds \lesssim
E^2K^{-2a}
\int_{t_-}^t
\langle p,A_\ell d[g_R]\rangle\,ds
\lesssim E^2K^{-2a}Y,
\end{aligned}
\]
where the constants are independent of \(\tau\in[0,1]\) and of the particular shift under consideration. This proves \eqref{eq:shift-bound}.
\end{proof}

\subsection{The origin of the second horizontal difference}

The following lemma provides a product estimate for shifted frequency blocks, distinguishing between low and high horizontal frequency scales.

\begin{lemma}\label{lem:product}
Let $h_1,h_2,h_3$ be blocks at horizontal
scales $K_1,K_2,K_3$, respectively. For $K_i>1$,
assume that
\[
\size(h_i)\lesssim1.
\]
At the lowest scale $K_i=1$, assume that
\[
|\xi_1|\leq2
\quad\text{on the horizontal Fourier support},
\qquad
\|h_i\|_{L^\infty}\lesssim B.
\]
For products of two factors, take $h_3=1$ and
$K_3=1$. Let
\begin{equation}\label{eq:shifted-product}
W(s,x)=\int_{\mathbb R^2}\kappa(y,z)
h_1^\ast(s,x)h_2^\ast(s,x)h_3^\ast(s,x)
\,d\omega,
\qquad |\kappa|\leq E,
\end{equation}
where each factor carries one of the shifts above,
and the scales and shifts are independent of $s$.
Denote
\[
K=\max(K_1,K_2,K_3).
\]
If $K_0=N^{b/a}\geq32$, then
\begin{equation}\label{eq:horizontal-product}
\int_{t_-}^t
|\langle p(s),W(s)\rangle|\,ds
\leq C(B) E
\begin{cases}
T_N, & K\leq K_0,\\[1mm]
K^{-2a}(Y+1+\log N), & K>K_0.
\end{cases}
\end{equation}
\end{lemma}
\begin{proof}
Since the product is symmetric with respect to relabeling its
factors, we may assume
\[
K=K_1\geq K_2\geq K_3.
\]
\noindent
\textbf{1. The case \(K\leq K_0\).}
By \(|\kappa|\leq E\) and the fact that \(d\omega\) has total mass
one, we have
\[
\begin{aligned}
\|W\|_{L^{\infty}}
 \leq
\int_{\mathbb R^2}|\kappa(y,z)|
 \|h_1^\ast\|_{L^{\infty}}
 \|h_2^\ast\|_{L^{\infty}}
 \|h_3^\ast\|_{L^{\infty}}\,d\omega \lesssim EB^3\lesssim E.
\end{aligned}
\]
Since \(p\geq0\) and \(\int_{\mathbb R^2}p(s,x)\,dx=1\), one gets
\[
|\langle p,W\rangle|
\leq \|W\|_{L^{\infty}}\|p\|_{L^{1}}
\lesssim E,
\]
which ensures
\[
\int_{t_-}^t|\langle p,W\rangle|\,ds
\lesssim E(t-t_-)
\leq ET_N.
\]
This establishes the first line of \eqref{eq:horizontal-product}.

\medskip
\noindent
\textbf{2. The case \(K_2\geq K/16\).}
In this case,
\[
K_1=K>K_0\geq32,\qquad K_2\geq K/16>2.
\]
Thus both \(h_1\) and \(h_2\) are high horizontal-frequency
blocks. Using \(|\kappa|\leq E\) and the \(L^\infty\) bound
for \(h_3\), we obtain
\[
\begin{aligned}
\int_{t_-}^t|\langle p,W\rangle|\,ds
\lesssim
E\int_{t_-}^t\int_{\mathbb R^2}
p(s,x)\int_{\mathbb R^2} |h_1^\ast h_2^\ast|\,d\omega
\,dx\,ds.
\end{aligned}
\]
It follows from Young's inequality that
\[
\begin{aligned}
 \int_{t_-}^t|\langle p,W\rangle|\,ds
& \lesssim E
\left(
\int_{t_-}^t\int_{\mathbb R^2}
p\int_{\mathbb R^2} |h_1^\ast|^2\,d\omega\,dx\,ds
\right)^{1/2}
\left(
\int_{t_-}^t\int_{\mathbb R^2}
p\int_{\mathbb R^2} |h_2^\ast|^2\,d\omega\,dx\,ds
\right)^{1/2}.
\end{aligned}
\]
By Lemma~\ref{lem:shift}, applied separately to the two
high-frequency blocks,
\[
\int_{t_-}^t\int_{\mathbb R^2}
p\int_{\mathbb R^2} |h_1^\ast|^2\,d\omega\,dx\,ds
 \lesssim K_1^{-2a}Y,\qquad
\int_{t_-}^t\int_{\mathbb R^2}
p\int_{\mathbb R^2} |h_2^\ast|^2\,d\omega\,dx\,ds
 \lesssim K_2^{-2a}Y.
\]
Therefore, it follows that
\[
\int_{t_-}^t|\langle p,W\rangle|\,ds
\lesssim E K_1^{-a}K_2^{-a}Y\lesssim E K^{-2a}Y.
\]
This proves the desired estimate in the first high-frequency
case.

\medskip
\noindent
\textbf{3. The case \(K_2<K/16\).}
This case implies that only the first factor has horizontal
frequency comparable to \(K\). We first claim
\begin{equation}\label{eq:one-input}
\begin{aligned}
|W(x)|^2
&\leq E^2\|h_2\|_{L^{\infty}}^2\|h_3\|_{L^{\infty}}^2
       \int_{\mathbb R^2} |h_1^\ast(x)|^2\,d\omega,\\
\int_{t_-}^t\int_{\mathbb R^2}p|W|^2\,dx\,ds
&\lesssim E^2K^{-2a}Y.
\end{aligned}
\end{equation}
Indeed, for each fixed \((s,x)\), Young's inequality gives
\[
\begin{aligned}
|W(x)|^2
&=\left|\int_{\mathbb R^2}\kappa h_1^\ast h_2^\ast h_3^\ast
                  \,d\omega\right|^2\\
&\leq
\left(\int_{\mathbb R^2}|\kappa|\,d\omega\right)
\left(\int_{\mathbb R^2}|\kappa|
 |h_1^\ast h_2^\ast h_3^\ast|^2\,d\omega\right)\\
&\leq E^2\|h_2\|_{L^{\infty}}^2\|h_3\|_{L^{\infty}}^2
       \int_{\mathbb R^2}|h_1^\ast|^2\,d\omega.
\end{aligned}
\]
Multiplying by \(p\geq0\) and integrating in space and time,
we obtain
\[
\begin{aligned}
\int_{t_-}^t\int_{\mathbb R^2}p|W|^2\,dx\,ds
 \lesssim E^2
\int_{t_-}^t\int_{\mathbb R^2}
p\int_{\mathbb R^2}|h_1^\ast|^2\,d\omega\,dx\,ds \lesssim E^2K^{-2a}Y,
\end{aligned}
\]
where the last inequality follows from Lemma~\ref{lem:shift}.

We next show that
\begin{equation}\label{eq:product-annulus}
\operatorname{supp}_{\xi_1}\widehat W
\subset
\left\{\frac K4\leq|\xi_1|\leq3K\right\}.
\end{equation}
A vertical translation of a function changes
its Fourier transform by a phase depending only on \(\xi_2\);
hence it does not change its horizontal Fourier support.
Consequently, we have
\[
\operatorname{supp}_{\xi_1}\widehat{h_1^\ast}
\subset
\left\{\frac K2\leq|\xi_1|\leq2K\right\},
\]
whereas
\[
\operatorname{supp}_{\xi_1}\widehat{h_i^\ast}
\subset[-2K_i,2K_i],
\quad i=2,\,3.
\]
The Fourier support of a product is contained in the
Minkowski sum of the Fourier supports of its factors.
Thus, if \(\xi_1\) belongs to the horizontal Fourier support
of \(h_1^\ast h_2^\ast h_3^\ast\), then the following lower bound holds:
\[
|\xi_1|
 \geq \frac K2-2K_2-2K_3
\geq \frac K4,\qquad
|\xi_1|
 \leq 2K+2K_2+2K_3
\leq 3K,
\]
where we used \(K_2,K_3<K/16\). This proves \eqref{eq:product-annulus}.

For each fixed time \(s\), we define
\[
\eta=Q_{\leq K/32}\sqrt p,
\qquad
\widehat\eta(\xi)
=\chi\left(\frac{32\xi_1}{K}\right)
 \widehat{\sqrt p}(\xi).
\]
As in \eqref{eq:eqdey011}, we have
\begin{equation}\label{eq:eta-orthogonality}
\int_{\mathbb R^2}\eta^2W\,dx=0.
\end{equation}
According to \eqref{eq:ascvny78}, one gets
\[
\begin{aligned}
\|\sqrt p-\eta\|_{L^{2}}^2
\leq CK^{-2a}
\|\Lambda_1^a\sqrt p\|_{L^{2}}^2.
\end{aligned}
\]
Integrating in time and using \eqref{eq:entropy}, we obtain
\begin{equation}\label{eq:horizontal-square}
\int_{t_-}^t\|\sqrt p-\eta\|_{L^{2}}^2\,ds
\lesssim K^{-2a}(1+\log N).
\end{equation}
Using \eqref{eq:eta-orthogonality}, we conclude
\begin{align}\label{eq:zxhup98}
\langle p,W\rangle
&=\int_{\mathbb R^2}(p-\eta^2)W\,dx =2\int_{\mathbb R^2}
\sqrt p\,W(\sqrt p-\eta)\,dx -\int_{\mathbb R^2}
W(\sqrt p-\eta)^2\,dx.
\end{align}
Regarding the first term, Young's inequality gives
\[
\begin{aligned}
 \left|\int_{\mathbb R^2}
\sqrt p\,W(\sqrt p-\eta)\,dx\right| \leq
\left(\int_{\mathbb R^2}p|W|^2\,dx\right)^{1/2}
\|\sqrt p-\eta\|_{L^{2}},
\end{aligned}
\]
which together with
\eqref{eq:one-input} and \eqref{eq:horizontal-square} imply
\[
\begin{aligned}
 \int_{t_-}^t
\left|\int_{\mathbb R^2}
\sqrt p\,W(\sqrt p-\eta)\,dx\right|\,ds
& \leq
\left(\int_{t_-}^t\int_{\mathbb R^2}
p|W|^2\,dx\,ds\right)^{1/2}
\left(\int_{t_-}^t
\|\sqrt p-\eta\|_{L^{2}}^2\,ds\right)^{1/2}\\
& \lesssim
E K^{-2a}\sqrt{Y(1+\log N)}.
\end{aligned}
\]
For the second term in \eqref{eq:zxhup98}, the
\(L^\infty\) bounds on the factors and the fact that
\(d\omega\) has mass one imply
\(\|W\|_{L^{\infty}}\lesssim E\), which yields
\[
\begin{aligned}
 \int_{t_-}^t
\left|\int_{\mathbb R^2}
W(\sqrt p-\eta)^2\,dx\right|\,ds
  \leq
\|W\|_{L^\infty_{s,x}}
\int_{t_-}^t\|\sqrt p-\eta\|_{L^{2}}^2\,ds  \lesssim
E K^{-2a}(1+\log N).
\end{aligned}
\]
Combining the two estimates and using
\[
\sqrt{Y(1+\log N)}
\leq \frac12\big(Y+1+\log N\big),
\]
we conclude that
\[
\int_{t_-}^t|\langle p,W\rangle|\,ds
\lesssim
E K^{-2a}(Y+1+\log N).
\]
This proves the second line of
\eqref{eq:horizontal-product}, and completes the proof.
\end{proof}

The same bound holds after a further average over
\(\tau\in[0,1]\), since
\[
\int_{t_-}^t\left|\int_0^1\langle p,W\rangle\,d\tau\right|ds
 \leq\int_0^1\int_{t_-}^t|\langle p,W\rangle|\,ds\,d\tau
\]
and the right side of \eqref{eq:horizontal-product} does not depend on
\(\tau\).

\section{Expanding and summing the commutators}\label{sec:source}

We complete the proof of Lemma~\ref{lem:source}. The purpose of this
section is to reduce every term in that lemma to the product estimate
of Lemma~\ref{lem:product}, with all frequency multiplicities and
coefficients displayed explicitly. There are three expressions to
control:
\[
F_V,\qquad A_L(g_VF_V),\qquad [u\cdot\nabla,A_L]g_V^2 .
\]
The first is the commutator source in the \(V\)-th vertical band.  The
second is the same source after multiplication by \(g_V\) and vertical
averaging.  The third is generated when the vertical averaging
operator is commuted past the transport field.  These terms have
different algebraic forms, but they share the same structure: after
Fourier localization, each is a finite sum (or an absolutely
convergent series) of products of horizontally localized factors
evaluated at a small collection of vertical translates.

We proceed in two stages.  First we fix the horizontal input scales
\(K_i\) and sum over all vertical scales.  In this stage it is
important not to estimate the factors separately before using the
commutator or the vertical kernel cancellation: doing so would lose
the factor \(V^{-1}\) in the low--high vertical interaction.  Second,
we sum over the horizontal scales.  The product estimate then supplies
\(K^{-2a}\) for \(K>K_0\), and the resulting dyadic series converges
precisely because \(2a>1\).

For fixed horizontal input scales \(K_i\), we shall show that the
coefficients \(E\) in Lemma~\ref{lem:product} satisfy
\begin{equation}\label{eq:vertical-sum}
\sum_{\text{vertical indices}} E\leq C K(1+\log N_0),
\qquad K=\max_i K_i .
\end{equation}
Throughout the vertical analysis, \(V\) is the output vertical
scale, \(R\) is the vertical scale of the velocity block, and \(S\)
is the vertical scale of the scalar block on which the transport
derivative falls.  The letters \(K_i\) always denote horizontal input
scales.  All implicit constants are independent
of these dyadic indices, of \(V,L\), and of the time endpoints; they
may depend on the fixed cutoffs, the parameters in the hypotheses,
and the a priori bound \(B\).

The following lemma quantifies the anisotropic multiplier bounds for the Riesz transform acting on a horizontally localized vertical block, including the corresponding vertical derivative estimates. The proof is deferred to Appendix~\ref{app22}.
\begin{lemma}\label{lem:riesz}
For horizontal scales \(K_1,K_2\), we set
\[
 v=\mathcal R^\perp Q_{K_1}g_R,\qquad h=Q_{K_2}g_S.
\]
Then, in the sense of \eqref{eq:symbol-size}, we have
\begin{equation*}
 \size(v_1)\lesssim\min\{1,R/K_1\},\qquad
 \size(v_2)\lesssim\min\{1,K_1/R\},
\end{equation*}
\begin{equation*}
 \size(\partial_2v_1)\lesssim R,\qquad
 \partial_2v_2=-\partial_1v_1,\qquad
 \size(\partial_2v_2)\lesssim \min\{K_{1},R\} ,
\end{equation*}
except at \(K_1=R=1\), where
\(\|v\|_{L^{\infty}}+\|\nabla v\|_{L^{\infty}}\lesssim M\).
\end{lemma}

We will also use the first moment of the vertical kernel. Recalling \eqref{eq:astyng78} and rescaling
\(k_V\), we have, including the lowest block \(V=1\),
\begin{equation}\label{eq:vertical-kernel}
 |k_V(y)|\lesssim\Phi_V(y),\qquad
 |yk_V(y)|\lesssim V^{-1}\Phi_V(y).
\end{equation}
The pointwise bounds in \eqref{eq:vertical-kernel} imply that
\begin{equation}\label{eq:low-vertical-kernel-factor}
yk_V(y)=\kappa_V(y)\Phi_V(y),
\qquad
\|\kappa_V\|_{L^\infty_y}\lesssim V^{-1}.
\end{equation}
Consequently, for every measurable function \(F\),
\[
\left|\int_{\mathbb R}yk_V(y)F(y)\,dy\right|
\leq \frac{C}{V}
\int_{\mathbb R}|F(y)|\Phi_V(y)\,dy.
\]
Thus, once the velocity difference is written in the form
\begin{equation}\label{eq:velocity-translate-difference}
v(x)-v(x-ye_2)
=
y\int_0^1
\partial_2v(x-\tau ye_2)\,d\tau,
\end{equation}
the resulting factor \(y\) converts the vertical kernel
into a bounded multiple of \(V^{-1}\Phi_V\).
In particular, taking absolute values after using the
difference structure preserves the gain \(V^{-1}\).
This first-moment gain compensates for the factor \(V\)
arising from a vertical derivative on a function localized
at vertical frequency \(V\).

\subsection{Low vertical frequencies of the velocity}

Recalling
\[
g_R=w_RP_R\theta,
\qquad
u_R=\mathcal R^\perp P_R\theta
    =\frac1{w_R}\mathcal R^\perp g_R,
\]
we have
\[
u=\sum_Ru_R,
\]
which implies
\begin{equation}\label{eq:decomposition}
\begin{aligned}
F_V
=
\sum_{R<V/64}w_V[u_R\cdot\nabla,P_V]\theta +
\sum_{R\geq V/64}
\left(u_R\cdot\nabla g_V
      -w_VP_V(u_R\cdot\nabla\theta)\right)\triangleq F_V^{(1)}+F_V^{(2)}.
\end{aligned}
\end{equation}
In this subsection we estimate $F_V^{(1)}$.
The term $F_V^{(2)}$ will be treated in the next subsection.
The main point in the first term $F_V^{(1)}$ is that the vertical frequency of the
scalar factor must be comparable to the output frequency \(V\).
Moreover, the commutator structure allows us to take a difference of
two translates of the velocity. This difference produces a factor
\(y\), which, together with the first moment estimate for the kernel
of \(P_V\), yields a gain of \(V^{-1}\).

We set
\[
v=Q_{K_1}\mathcal R^\perp g_R,
\qquad
h=Q_{K_2}g_S,
\]
where \(Q_{K_1}\) and \(Q_{K_2}\) are the horizontal
Littlewood--Paley projections. Thus the corresponding pieces of
\(u_R\) and \(\theta\) are $\frac1{w_R}v$ and $\frac1{w_S}h$, respectively.
Consequently, the contribution of the pair \((R,S)\), with
horizontal scales \(K_1,K_2\), to the low-vertical-frequency
commutator is
\begin{align}\label{eq:low-vertical-pair}
\frac{w_V}{w_Rw_S}
\left(v\cdot\nabla P_Vh-P_V(v\cdot\nabla h)\right).
\end{align}
We now determine which scalar vertical scales \(S\) can occur.
Since \(R<V/64\), the vertical Fourier support of \(v\) satisfies
\begin{align}\label{eq:sdv512}
|\xi_2|\leq 2R<\frac V{32}.
\end{align}
On the one hand, suppose first that
\[
P_V(v\cdot\nabla h)\neq0.
\]
Let \(\xi_2\) and \(\zeta_2\) denote the vertical Fourier variables
of \(v\) and \(h\), respectively. The output projection \(P_V\)
forces
\[
\frac V2\leq|\xi_2+\zeta_2|\leq2V.
\]
Combining this with \eqref{eq:sdv512} implies
\[
\frac{15V}{32}
\leq|\zeta_2|
\leq\frac{65V}{32}.
\]
On the other hand, if \(P_Vh\neq0\), the overlap of the vertical
Fourier supports of \(P_V\) and \(P_S\) implies
\[
\frac V4\leq S\leq4V.
\]
Combining the above two cases, we may use the slightly larger range
\begin{equation}\label{eq:low-vertical-S-range}
\frac V8\leq S\leq8V.
\end{equation}
Since all vertical scales are dyadic, there are at most seven
possible values of \(S\) in this range
\[
S\in
\left\{\frac V8,\frac V4,\frac V2,V,2V,4V,8V\right\}.
\]
Moreover, by the weight comparison
\eqref{eq:weight-ratio}, we have
\begin{equation}\label{eq:low-vertical-weight-ratio}
\frac{w_V}{w_S}\lesssim1,
\qquad
\frac V8\leq S\leq8V.
\end{equation}
Recall that
\[
P_Vf(x)
=\int_{\mathbb R}k_V(y)f(x-ye_2)\,dy,
\qquad e_2=(0,1).
\]
Using this representation for both terms in
\eqref{eq:low-vertical-pair}, we get
\[
\begin{aligned}
&v(x)\cdot\nabla P_Vh(x)
   -P_V(v\cdot\nabla h)(x)\\
& =
\int_{\mathbb R}k_V(y)
\left[
v(x)\cdot\nabla h(x-ye_2)
-v(x-ye_2)\cdot\nabla h(x-ye_2)
\right]\,dy\\
& =
\int_{\mathbb R}k_V(y)
\big(v(x)-v(x-ye_2)\big)
\cdot\nabla h(x-ye_2)\,dy.
\end{aligned}
\]
By \eqref{eq:velocity-translate-difference},
it follows that
\begin{equation}\label{eq:low-vertical-kernel-identity}
\begin{aligned}
&\frac{w_V}{w_Rw_S}
\left(v\cdot\nabla P_Vh-P_V(v\cdot\nabla h)\right)(x)\\
& =
\frac{w_V}{w_Rw_S}
\int_0^1\int_{\mathbb R}
yk_V(y)\,
\partial_2v(x-\tau ye_2)
\cdot\nabla h(x-ye_2)
\,dy\,d\tau.
\end{aligned}
\end{equation}
Therefore, after taking the velocity difference, the kernel
contributes \(V^{-1}\), rather than a factor of \(V\).
This is the key gain in the low-vertical-frequency regime.

We now estimate the two components of
\(\partial_2v\cdot\nabla h\) separately. The estimates will also
identify the precise coefficient to which
Lemma~\ref{lem:product} is applied.

\medskip
\noindent
\textbf{Estimate of the first component: $\partial_2v_1\,\partial_1h$.}
By Lemma~\ref{lem:riesz}, the horizontal multiplier size of
\(\partial_2v_1\) is bounded by \(CR\). Since \(h\) has horizontal
frequency \(K_2\), the multiplier size of \(\partial_1h\) is
bounded by \(CK_2\). In view of
\eqref{eq:low-vertical-weight-ratio} and
\eqref{eq:low-vertical-kernel-factor}, the scalar coefficient
associated with this product is bounded by
\[
\begin{aligned}
E_1
&\lesssim
\frac{w_V}{w_Rw_S}\,R K_2\,\frac1V \lesssim
\frac{R K_2}{Vw_R}
\lesssim\frac{K_2}{w_R}
\lesssim\frac K{w_R},
\end{aligned}
\]
where $K=\max\{K_1,K_2\}$. To put this term in the form required by
Lemma~\ref{lem:product}, we denote
\[
H_1=R^{-1}\partial_2v_1,
\qquad
H_2=K_2^{-1}\partial_1h,
\qquad
H_3=1.
\]
The multiplier estimates in Lemma~\ref{lem:riesz} and
\eqref{eq:symbol-size} give
\[
\size(H_1)+\size(H_2)\lesssim1.
\]
For each fixed \(\tau\in[0,1]\), the first component of
\eqref{eq:low-vertical-kernel-identity} can now be written as
\[
W_{1,\tau}(x)
=
\int_{\mathbb R}
\kappa_1(y)
H_1(x-\tau ye_2)
H_2(x-ye_2)
H_3(x)\,
\Phi_V(y)\,dy,
\]
where
\[
\kappa_1(y)
=
\frac{w_V R K_2}{w_Rw_S}\,\kappa_V(y),\qquad \|\kappa_1\|_{L^\infty_y}
\lesssim
\frac{R K_2}{Vw_R}
\lesssim\frac K{w_R}.
\]
Consequently, \(W_{1,\tau}\) is a shifted product of exactly
the type covered by Lemma~\ref{lem:product}, with the third
factor equal to \(1\).

\medskip
\noindent
\textbf{Estimate of the second component: $\partial_2v_2\,\partial_2h$.}
Since $\partial_2v_2=-\partial_1v_1$, the horizontal multiplier estimate in Lemma~\ref{lem:riesz}
therefore gives
\[
\size(\partial_2v_2)\lesssim K_1.
\]
On the other hand, the vertical frequency of \(h\) is \(S\), which yields
\[
\size(\partial_2h)\lesssim S.
\]
Using again the first-moment estimate for \(k_V\), we obtain
\[
\begin{aligned}
E_2
 \lesssim
\frac{w_V}{w_Rw_S}\,K_1S\,\frac1V \lesssim
\frac{K_1S}{Vw_R}
\lesssim\frac{K_1}{w_R}
\lesssim\frac K{w_R}.
\end{aligned}
\]
For the application of Lemma~\ref{lem:product}, we set
\[
H_1=K_1^{-1}\partial_2v_2,
\qquad
H_2=S^{-1}\partial_2h,
\qquad
H_3=1.
\]
The preceding multiplier estimates imply
\[
\size(H_1)+\size(H_2)\lesssim1.
\]
For each fixed \(\tau\in[0,1]\), the second component of
\eqref{eq:low-vertical-kernel-identity} is
\[
W_{2,\tau}(x)
=
\int_{\mathbb R}
\kappa_2(y)
H_1(x-\tau ye_2)
H_2(x-ye_2)
H_3(x)\,
\Phi_V(y)\,dy,
\]
where
\[
\kappa_2(y)
=
\frac{w_VK_1S}{w_Rw_S}\,\kappa_V(y),\qquad \|\kappa_2\|_{L^\infty_y}
\lesssim
\frac{K_1S}{Vw_R}
\lesssim\frac K{w_R}.
\]
Thus \(W_{2,\tau}\) also has the form required by
Lemma~\ref{lem:product}.

Therefore, for every fixed \(\tau\in[0,1]\), we have that
\[
E\lesssim\frac K{w_R}.
\]
Applying Lemma~\ref{lem:product}, we obtain, for \(j=1,2\),
\[
\int_{t_-}^t
\left|\langle p,W_{j,\tau}\rangle\right|\,ds
\lesssim
\frac K{w_R}
\begin{cases}
T_N,&K\leq K_0,\\[2mm]
K^{-2a}(Y+1+\log N),&K>K_0.
\end{cases}
\]
By Tonelli's theorem, one has
\[
\begin{aligned}
 \int_{t_-}^t
\left|
\int_0^1\langle p,W_{j,\tau}\rangle\,d\tau
\right|\,ds &\leq
\int_0^1\int_{t_-}^t
\left|\langle p,W_{j,\tau}\rangle\right|
\,ds\,d\tau\\
& \lesssim
\frac K{w_R}
\begin{cases}
T_N,&K\leq K_0,\\[2mm]
K^{-2a}(Y+1+\log N),&K>K_0.
\end{cases}
\end{aligned}
\]
Combining the two components, we conclude that, for every
admissible tuple \((R,S,K_1,K_2)\), the corresponding
low-vertical-frequency contribution satisfies
\begin{equation*}
\begin{aligned}
 \int_{t_-}^t
\left|
\left\langle p,\,
\frac{w_V}{w_Rw_S}
\left(v\cdot\nabla P_Vh-P_V(v\cdot\nabla h)\right)
\right\rangle
\right|\,ds \lesssim
\frac K{w_R}
\begin{cases}
T_N,&K\leq K_0,\\[2mm]
K^{-2a}(Y+1+\log N),&K>K_0.
\end{cases}
\end{aligned}
\end{equation*}
It remains to sum over the admissible vertical scales \(S\) and
the low velocity scales \(R\).
For each fixed \(V\), the scalar scale \(S\) belongs to the
seven-element set in \eqref{eq:low-vertical-S-range}. Thus the
summation over \(S\) costs only a fixed constant. The horizontal
frequency summations are those already included in the
corresponding horizontal product estimate.
For the velocity scale, we use
\eqref{eq:sum-weights}
\[
\sum_R\frac1{w_R}
\lesssim 1+\log N_0.
\]
Consequently, the total coefficient arising from the
low-vertical-frequency regime is bounded by
\[
\begin{aligned}
\sum_{R<V/64}
\sum_{V/8\leq S\leq8V}
\frac K{w_R}
 \lesssim
K\sum_{R<V/64}\frac1{w_R} \lesssim K(1+\log N_0).
\end{aligned}
\]
This proves the desired estimate for the part of
\(F_V\) corresponding to \(R<V/64\).

\subsection{Velocity at comparable or higher vertical frequencies}
\label{subsec:comparable-higher-vertical-velocity}

We now consider the range
\[
R\geq \frac{V}{64}.
\]
In this regime, the vertical frequency of the velocity is no longer
much smaller than the output frequency. Consequently, the
difference representation used in the preceding subsection does
not yield a useful small factor. We therefore estimate the two
terms in the second sum of \eqref{eq:decomposition} separately:
\[
u_R\cdot\nabla g_V
\qquad\text{and}\qquad
-w_VP_V(u_R\cdot\nabla\theta).
\]

The first term contains only the scalar block \(g_V\), so there is
no additional summation over a scalar vertical frequency. For the
second term, we decompose the scalar into vertical blocks \(g_S\).
Although both \(R\) and \(S\) may be much larger than \(V\), the
output frequency restriction implies that, for each fixed pair
\((V,S)\), only a uniformly bounded number of velocity scales
\(R\) can contribute. This finite multiplicity, together with the
weight \(w_S^{-1}\), is the key to summing the high--high
interactions.

\medskip
\noindent
\textbf{1. The unprojected transport term: $u_R\cdot\nabla g_V$.}
In this term the scalar factor is \(g_V\) itself. Hence its
vertical frequency is fixed at \(V\), and there is no sum over
\(S\).
We decompose the scalar into horizontal blocks by writing
\begin{equation*}
v=Q_{K_1}\mathcal R^\perp g_R,\qquad h=Q_{K_2}g_V.
\end{equation*}
The corresponding contribution is
\[
\frac1{w_R}v\cdot\nabla h
=
\frac1{w_R}
\left(v_1\partial_1h+v_2\partial_2h\right).
\]
For the horizontal derivative, Lemma~\ref{lem:riesz} and
\eqref{eq:symbol-size} give
\[
\size(v_1)\lesssim1,
\qquad
\size(\partial_1h)\lesssim K_2.
\]
Therefore the coefficient of the normalized product
\(v_1(K_2^{-1}\partial_1h)\) is bounded by
\[
E_1\lesssim\frac{K_2}{w_R}.
\]
For the vertical derivative, we have
\[
\size(v_2)\lesssim\frac{K_1}{R},
\]
where we have used the weaker bound
\(\min\{1,K_1/R\}\leq K_1/R\). Since the scalar block has vertical frequency
\(V\), one has
\[
\size(\partial_2h)\lesssim V.
\]
It follows that
\[
E_2\lesssim\frac1{w_R}\frac{K_1}{R}V.
\]
The condition \(R\geq V/64\) gives
\[
E_2\lesssim\frac{64K_1}{w_R}.
\]
Combining the two components, we obtain
\begin{equation*}
E_{\mathrm{unproj}}
\lesssim
\frac1{w_R}\left(K_2+K_1\right)
\lesssim\frac K{w_R}.
\end{equation*}
For the first component, we take
\[
H_1=v_1,\qquad
H_2=K_2^{-1}\partial_1h,\qquad
H_3=1.
\]
For the second component, we take
\[
H_1=\frac{R}{K_1}v_2,\qquad
H_2=V^{-1}\partial_2h,\qquad
H_3=1.
\]
They are therefore
special cases of \eqref{eq:shifted-product}, with all shifts equal
to zero and with the averaging measure having total mass one.
Lemma~\ref{lem:product} consequently gives
\begin{equation*}
\begin{aligned}
\int_{t_-}^t
\left|\left\langle p,\frac1{w_R}v\cdot\nabla h\right\rangle\right|
\,ds\lesssim
\frac K{w_R}
\begin{cases}
T_N,&K\leq K_0,\\[2mm]
K^{-2a}(Y+1+\log N),&K>K_0.
\end{cases}
\end{aligned}
\end{equation*}
Summing over \(R\geq V/64\), and using
\eqref{eq:sum-weights}, we obtain
\[
\sum_{R\geq V/64}E_{\mathrm{unproj}}
\lesssim K\sum_R\frac1{w_R}
\lesssim K(1+\log N_0).
\]
This proves the required vertical coefficient bound for the
unprojected transport term.

\medskip
\noindent
\textbf{2. The projected transport term: $w_VP_V(u_R\cdot\nabla\theta)$.}
Unlike the preceding term, the scalar factor on which the
transport derivative falls can have any vertical frequency.
We therefore decompose
\[
\theta=\sum_S P_S\theta
=\sum_S\frac1{w_S}g_S.
\]
For fixed \(R,S\), we set
\[
v=Q_{K_1}\mathcal R^\perp g_R,
\qquad
h=Q_{K_2}g_S.
\]
The corresponding contribution is
\[
-\frac{w_V}{w_Rw_S}P_V(v\cdot\nabla h).
\]
Using the kernel representation of \(P_V\), it becomes
\begin{equation}\label{eq:projected-pair}
-\frac{w_V}{w_Rw_S}
\int_{\mathbb R}k_V(y)
(v\cdot\nabla h)(x-ye_2)\,dy.
\end{equation}
The crucial point is that the output projection restricts the
possible pairs \((R,S)\). We establish this restriction before
estimating the product.
Let \(\xi_2\) and \(\zeta_2\) denote the vertical Fourier variables
of \(v\) and \(h\), respectively. Since the product is projected
by \(P_V\), a nonzero contribution requires
\[
|\xi_2+\zeta_2|\leq2V.
\]
If \(S>1\), the vertical support of \(h\) gives
\[
|\zeta_2|\geq\frac S2.
\]
Consequently,
\[
\frac S2
\leq|\zeta_2|
\leq|\xi_2+\zeta_2|+|\xi_2|
\leq2V+2R,
\]
and hence
\[
S\leq4(V+R).
\]
If \(S=1\), this last inequality is automatic because \(V,R\geq1\).
Thus, in all cases, we have
\begin{equation}\label{eq:high-vertical-S-upper}
S\leq4(V+R).
\end{equation}
Similarly, if \(R>1\), the vertical support of \(v\) gives
\[
|\xi_2|\geq\frac R2.
\]
It follows that
\[
\frac R2
\leq|\xi_2|
\leq|\xi_2+\zeta_2|+|\zeta_2|
\leq2V+2S,
\]
which implies
\[
R\leq4(V+S).
\]
This inequality is also automatic when \(R=1\). Therefore
\begin{equation}\label{eq:high-vertical-R-upper}
R\leq4(V+S).
\end{equation}
Combining $V\leq64R$ with \eqref{eq:high-vertical-S-upper} yields
\[
S\leq4(V+R)\leq4(64R+R)=260R.
\]
On the other hand, \eqref{eq:high-vertical-R-upper} implies
\[
R\leq4(V+S)\leq8\max\{V,S\}.
\]
Together, these estimates give
\begin{equation}\label{eq:fixed-S}
\frac{\max\{V,S\}}{260}
\leq R
\leq8\max\{V,S\}.
\end{equation}
In particular, for fixed \(V\) and \(S\), the velocity scale \(R\)
belongs to a dyadic interval whose endpoint ratio is at most
\[
8\cdot260=2080<2^{12}.
\]
Thus there are at most
\[
1+\left[\log_2(2080)\right]=12
\]
possible dyadic values of \(R\). We have proved the uniform
multiplicity estimate
\begin{equation}\label{eq:high-vertical-R-multiplicity}
\#\left\{
R:\ R\geq V/64,\
\operatorname{supp}(P_V(v\cdot\nabla h))\neq\varnothing
\right\}
\leq12
\end{equation}
for every fixed pair \((V,S)\).

We now estimate the two components of
\[
v\cdot\nabla h
=v_1\partial_1h+v_2\partial_2h.
\]
For the horizontal derivative, we have
\[
\size(v_1)\lesssim1,
\qquad
\size(\partial_1h)\lesssim K_2.
\]
For the vertical derivative, we use
\[
\size(v_2)\lesssim\frac{K_1}{R},
\qquad
\size(\partial_2h)\lesssim S.
\]
It follows that the total multiplier cost of the product is bounded
by
\[
K_2+\frac{K_1}{R}S.
\]
The coefficient in \eqref{eq:projected-pair} is therefore bounded
by
\[
E_{\mathrm{proj}}
\lesssim
\frac{w_V}{w_Rw_S}
\left(K_2+\frac{K_1S}{R}\right).
\]
Since \(V\leq64R\), the weight comparison
\eqref{eq:weight-ratio} gives $w_V\leq 64^2w_R$.
Moreover, \eqref{eq:fixed-S} implies \(S\leq260R\). Hence, we conclude
\begin{align}\label{eq:projected-coefficient}
E_{\mathrm{proj}}
\lesssim
\frac1{w_S}
\left(K_2+\frac{K_1S}{R}\right)
\lesssim
\frac1{w_S}(K_2+260K_1)
\lesssim\frac K{w_S}.
\end{align}

We next put the projected product explicitly into the form
required by Lemma~\ref{lem:product}. By the kernel estimate
\eqref{eq:vertical-kernel}, we may write
\[
k_V(y)=\kappa_V(y)\Phi_V(y),
\qquad
\|\kappa_V\|_{L^\infty_y}\lesssim1.
\]
For the horizontal derivative, we define
\[
H_1=v_1,\qquad
H_2=K_2^{-1}\partial_1h,\qquad
H_3=1.
\]
Then the horizontal component of
\eqref{eq:projected-pair} is
\[
-\int_{\mathbb R}
\kappa_{\mathrm{hor}}(y)
H_1(x-ye_2)H_2(x-ye_2)H_3(x)
\Phi_V(y)\,dy,
\]
where
\[
\kappa_{\mathrm{hor}}(y)
=
\frac{w_VK_2}{w_Rw_S}\kappa_V(y),\qquad \|\kappa_{\mathrm{hor}}\|_{L^\infty_y}
\lesssim\frac K{w_S}.
\]
For the vertical derivative, we use the normalization
\[
H_1=\frac R{K_1}v_2,\qquad
H_2=S^{-1}\partial_2h,\qquad
H_3=1.
\]
The multiplier size of \(H_1\) is bounded by
\[
\size(H_1)
\lesssim\frac R{K_1}\frac{K_1}{R}
\lesssim1,
\]
and \(\size(H_2)\lesssim1\). The corresponding coefficient is
\[
\kappa_{\mathrm{ver}}(y)
=
\frac{w_VK_1S}{Rw_Rw_S}\kappa_V(y),
\]
which satisfies
\[
\begin{aligned}
\|\kappa_{\mathrm{ver}}\|_{L^\infty_y}
\lesssim\frac K{w_S}.
\end{aligned}
\]

Therefore, in both cases, we have
\[
E\lesssim\frac K{w_S}.
\]
We conclude that, for every admissible pair \((R,S)\),
\begin{equation*}
\begin{aligned}
 \int_{t_-}^t
\left|
\left\langle p,\,
-\frac{w_V}{w_Rw_S}P_V(v\cdot\nabla h)
\right\rangle
\right|\,ds \lesssim
\frac K{w_S}
\begin{cases}
T_N,&K\leq K_0,\\[2mm]
K^{-2a}(Y+1+\log N),&K>K_0.
\end{cases}
\end{aligned}
\end{equation*}

We now sum the coefficient estimates over \(R\) and \(S\).
For each fixed \(S\), the frequency restriction
\eqref{eq:fixed-S} shows that there are at most twelve possible
dyadic velocity scales \(R\). It thus gives
\[
\begin{aligned}
\sum_S\sum_{\substack{R\geq V/64\\
\operatorname{supp}(P_V(v\cdot\nabla h))\neq\varnothing}}
E_{\mathrm{proj}}
&\lesssim
K\sum_S\frac1{w_S}\\
&\lesssim K(1+\log N_0),
\end{aligned}
\]
where we used \eqref{eq:projected-coefficient},
\eqref{eq:high-vertical-R-multiplicity}, and
\eqref{eq:sum-weights}.
Combining the estimates for the unprojected and projected terms,
we have proved that the contribution of the regime
\(R\geq V/64\) satisfies the required vertical coefficient bound
\[
\sum_{\text{vertical indices}}E
\lesssim K(1+\log N_0).
\]
Together with the low-vertical-frequency estimates, this establishes the desired bound
\eqref{eq:vertical-sum} for the two terms in
\eqref{eq:decomposition}.

\subsection{The product with the output band}
\label{subsec:product-output-band}

We now estimate the term
\[
A_L(g_VF_V).
\]
We make this observation precise by treating separately the three
types of terms in the decomposition \eqref{eq:decomposition}:
\[
\begin{aligned}
&w_V[u_R\cdot\nabla,P_V]\theta,
&& R<V/64,\\
&u_R\cdot\nabla g_V,
&& R\geq V/64,\\
&-w_VP_V(u_R\cdot\nabla\theta),
&& R\geq V/64.
\end{aligned}
\]
Throughout this subsection, we fix the horizontal input scales
\(K_1,K_2,K_3\), and write
\[
K=\max\{K_1,K_2,K_3\}.
\]
For the corresponding horizontally localized factors, set
\[
v=\mathcal R^\perp Q_{K_1}g_R,\qquad
h=Q_{K_2}g_S,\qquad
h_3=Q_{K_3}g_V.
\]
Thus the corresponding velocity and scalar blocks are
\(v/w_R\) and \(h/w_S\), while \(h_3\) is a block of the
additional output factor \(g_V\). By the multiplier bounds and
the definition of the horizontal block size,
\[
\size(h_3)\lesssim 1.
\]
Recalling the averaging operator
\[
A_Lf(x)=\int_{\mathbb R}\Phi_L(z)f(x-ze_2)\,dz,
\]
expanding \(g_V\) into its horizontal blocks,
each term in \(A_L(g_VF_V)\) contains the additional factor
\[
h_3(x-ze_2).
\]
We still use the product measure
\[
d\omega(y,z)=\Phi_V(y)\Phi_L(z)\,dy\,dz.
\]

\medskip
\noindent
\textbf{1. The low--high commutator: \(R<V/64\).}

For these velocity blocks, the commutator must be kept in its
difference form. Recall from \eqref{eq:low-vertical-kernel-identity} that its
contribution is
\[
\frac{w_V}{w_Rw_S}
\int_0^1\int_{\mathbb R}
yk_V(y)\,
\partial_2v(x-\tau ye_2)\cdot
\nabla h(x-ye_2)\,dy\,d\tau,
\]
where \(S\) is restricted to the fixed finite range
\[
V/8\leq S\leq 8V.
\]
After multiplication by \(h_3\) and application of \(A_L\), the
corresponding expression becomes
\begin{equation}\label{eq:output-low-commutator}
\begin{aligned}
\frac{w_V}{w_Rw_S}
\int_0^1\iint_{\mathbb R^2}
&\Phi_L(z)\,yk_V(y)\,
h_3(x-ze_2)\\
&\quad\times
\partial_2v(x-(z+\tau y)e_2)
\cdot
\nabla h(x-(z+y)e_2)
\,dy\,dz\,d\tau .
\end{aligned}
\end{equation}
We estimate the two components of the dot product separately.

For the horizontal component, Lemma~\ref{lem:riesz} gives
\[
\size(\partial_2v_1)\lesssim R,
\qquad
\size(\partial_1h)\lesssim K_2.
\]
Using \eqref{eq:vertical-kernel}, we can write
\[
yk_V(y)=\kappa_V(y)\Phi_V(y),
\qquad
|\kappa_V(y)|\lesssim V^{-1}.
\]
Since \(S\sim V\), the weight comparison gives
\[
\frac{w_V}{w_S}\lesssim 1.
\]
It follows that the coefficient of the normalized product
\[
\left(R^{-1}\partial_2v_1\right)
\left(K_2^{-1}\partial_1h\right)h_3
\]
is bounded by
\begin{equation}\label{eq:output-low-horizontal}
E_{\mathrm{low},1}
\lesssim
\frac{w_V}{w_Rw_S}\,
\frac{R K_2}{V}
\lesssim
\frac{K_2}{w_R}\frac RV
\lesssim \frac K{w_R}.
\end{equation}

For the vertical component, we use $\partial_2v_2=-\partial_1v_1$
and hence
\[
\size(\partial_2v_2)\lesssim K_1.
\]
Since \(\size(\partial_2h)\lesssim S\), the coefficient of
\[
\left(K_1^{-1}\partial_2v_2\right)
\left(S^{-1}\partial_2h\right)h_3
\]
satisfies
\begin{equation}\label{eq:output-low-vertical}
\begin{aligned}
E_{\mathrm{low},2}
 \lesssim
\frac{w_V}{w_Rw_S}\,
\frac{K_1S}{V} \lesssim
\frac{K_1}{w_R}\frac SV
\lesssim \frac K{w_R}.
\end{aligned}
\end{equation}

We next verify that Lemma~\ref{lem:product} applies to
\eqref{eq:output-low-commutator}. For the horizontal component,
the three normalized factors are
\[
H_1=R^{-1}\partial_2v_1,\qquad
H_2=K_2^{-1}\partial_1h,\qquad
H_3=h_3,
\]
and their vertical shifts are respectively
\[
z+\tau y,\qquad z+y,\qquad z.
\]
For the vertical component, we take
\[
H_1=K_1^{-1}\partial_2v_2,\qquad
H_2=S^{-1}\partial_2h,\qquad
H_3=h_3,
\]
with the same shifts. All three factors have uniformly bounded
multiplier size. Moreover, the coefficient multiplying
\(\Phi_V(y)\Phi_L(z)\) is bounded by \(CK/w_R\), by
\eqref{eq:output-low-horizontal} and
\eqref{eq:output-low-vertical}. The shift pattern
\[
(z+\tau y,\ z+y,\ z)
\]
is among those allowed in Lemma~\ref{lem:shift}. Therefore
Lemma~\ref{lem:product} yields, for either component,
\begin{equation*}
\int_{t_-}^t
\left|\left\langle p,
  \text{the corresponding term in }
  A_L(g_VF_V)\right\rangle\right|\,ds
\lesssim
\frac K{w_R}
\begin{cases}
T_N,&K\leq K_0,\\[2mm]
K^{-2a}(Y+1+\log N),&K>K_0.
\end{cases}
\end{equation*}
There are at most seven dyadic values of \(S\) in
\([V/8,8V]\). Hence, summing the coefficients over the vertical
indices in this low--high case gives
\begin{equation}\label{eq:output-low-vertical-sum}
\sum_{R<V/64}\ \sum_{V/8\leq S\leq8V}
E_{\mathrm{low}}
\lesssim
K\sum_R\frac1{w_R}
\lesssim K(1+\log N_0).
\end{equation}

\medskip
\noindent
\textbf{2. The unprojected term: \(R\geq V/64\).}

We now consider \(u_R\cdot\nabla g_V\). In this case the scalar
factor has vertical scale exactly \(V\). Therefore, there is no independent
sum over \(S\). After multiplication by \(h_3\) and application of
\(A_L\), the corresponding expression is
\begin{equation}\label{eq:output-unprojected}
\frac1{w_R}
\iint_{\mathbb R^2}
\Phi_L(z)\Phi_V(y)\,
h_3(x-ze_2)\,
(v\cdot\nabla h)(x-ze_2)
\,dy\,dz,
\end{equation}
where now \(h=Q_{K_2}g_V\). We point out that the \(y\)-integration is a harmless
unit-mass factor; it is included only to put the expression in the
form required by Lemma~\ref{lem:product}.

For the horizontal component, the coefficient of
\[
v_1\,(K_2^{-1}\partial_1h)\,h_3
\]
is bounded by \(K_2/w_R\), since \(\size(v_1)\lesssim1\).
For the vertical component, we use
\[
\size(v_2)\lesssim \frac{K_1}{R},
\qquad
\size(\partial_2h)\lesssim V.
\]
Thus the coefficient of
\[
\left(\frac R{K_1}v_2\right)
\left(V^{-1}\partial_2h\right)h_3
\]
is bounded by \(K_1V/(Rw_R)\). Since \(R\geq V/64\), we obtain
\[
\frac{K_1V}{Rw_R}\lesssim\frac K{w_R}.
\]
Combining the two components, we obtain
\[
E_{\mathrm{unproj}}
\lesssim\frac K{w_R}.
\]
The normalized factors in \eqref{eq:output-unprojected} have
vertical shifts
\[
(z,z,z).
\]
This is an admissible shift pattern in Lemma~\ref{lem:shift}.
Consequently, it yields
\begin{equation*}
\int_{t_-}^t
\left|\left\langle p,\frac{1}{w_R}
 A_L\big(h_3(v\cdot\nabla Q_{K_2}g_V)\big)
\right\rangle\right|\,ds
\lesssim
\frac K{w_R}
\begin{cases}
T_N,&K\leq K_0,\\[2mm]
K^{-2a}(Y+1+\log N),&K>K_0.
\end{cases}
\end{equation*}
Summing over \(R\geq V/64\), we find
\begin{equation}\label{eq:output-unprojected-sum}
\sum_{R\geq V/64}E_{\mathrm{unproj}}
\lesssim K\sum_R\frac1{w_R}
\lesssim K(1+\log N_0).
\end{equation}

\medskip
\noindent
\textbf{3. The projected product: \(R\geq V/64\).}

It remains to estimate
\[
-w_VP_V(u_R\cdot\nabla\theta).
\]
For fixed vertical input scales \(R,S\), its horizontally localized
contribution is given by \eqref{eq:projected-pair}. After
multiplication by \(h_3\) and application of \(A_L\), it becomes
\begin{equation*}
-\frac{w_V}{w_Rw_S}
\iint_{\mathbb R^2}
 \Phi_L(z)k_V(y)\,
h_3(x-ze_2)
(v\cdot\nabla h)(x-(z+y)e_2)
\,dy\,dz .
\end{equation*}
We retain the output kernel \(k_V\), since its Fourier support
restriction is essential for summing over \(R\) and \(S\).
Arguing as the proof for \eqref{eq:projected-coefficient}, we thus have
\begin{equation}\label{eq:output-projected-coefficient}
E_{\mathrm{proj}}
 \lesssim \frac K{w_S}.
\end{equation}
For completeness, we verify the product structure required by
Lemma~\ref{lem:product}. For the horizontal component, we take
\[
H_1=v_1,\qquad
H_2=K_2^{-1}\partial_1h,\qquad
H_3=h_3.
\]
For the vertical component, we take
\[
H_1=\frac R{K_1}v_2,\qquad
H_2=S^{-1}\partial_2h,\qquad
H_3=h_3.
\]
All these factors have uniformly bounded multiplier size. In both
cases, the vertical shifts of \((H_1,H_2,H_3)\) are
\[
(z+y,z+y,z).
\]
The coefficient multiplying the probability measure
\(d\omega\) is bounded by \(CK/w_S\), by
\eqref{eq:output-projected-coefficient}.
The shift pattern is
admissible in Lemma~\ref{lem:shift}, and hence Lemma~\ref{lem:product}
implies
\begin{equation*}
\int_{t_-}^t
\left|\left\langle p,
 -\frac{w_V}{w_Rw_S}A_L\big(h_3P_V(v\cdot\nabla Q_{K_2}g_S)\big)
\right\rangle\right|\,ds\lesssim
\frac K{w_S}
\begin{cases}
T_N,&K\leq K_0,\\[2mm]
K^{-2a}(Y+1+\log N),&K>K_0.
\end{cases}
\end{equation*}
We now sum the coefficients. For each fixed \(S\), there are at
most twelve admissible dyadic values of \(R\), by
\eqref{eq:high-vertical-R-multiplicity}. Thus, one has
\begin{equation} \label{aser78}
\sum_S\sum_{R\geq V/64}E_{\mathrm{proj}}
\lesssim
K\sum_S\frac1{w_S}\lesssim K(1+\log N_0).
\end{equation}

We collect the three cases. The low--high commutator contribution
satisfies \eqref{eq:output-low-vertical-sum}; the unprojected
contribution satisfies \eqref{eq:output-unprojected-sum}; and the
projected contribution satisfies \eqref{aser78}. Hence, for each fixed
collection of horizontal input scales, we get
\[
\sum_{\text{all vertical indices}}E
\lesssim
K\left(
\sum_R\frac1{w_R}
+\sum_S\frac1{w_S}
\right)\lesssim K(1+\log N_0).
\]
This is precisely the vertical coefficient bound
\eqref{eq:vertical-sum} for the term \(A_L(g_VF_V)\).
The product estimate of Lemma~\ref{lem:product} applies uniformly
to all the shift patterns used above. Thus, after the vertical
summation, the contribution of \(A_L(g_VF_V)\) is bounded by
\[
CK(1+\log N_0)
\begin{cases}
T_N,&K\leq K_0,\\[2mm]
K^{-2a}(Y+1+\log N),&K>K_0.
\end{cases}
\]

\subsection{Commuting the vertical average with transport}
\label{subsec:average-transport-commutator}

We now estimate the commutator between the transport operator and
the vertical averaging operator,
\[
[u\cdot\nabla,A_L]g_V^2.
\]
Unlike the terms involving $F_V$, this commutator contains a
vertical difference of the velocity. The main point is to exploit
this difference before estimating the derivative of the averaging
kernel. In particular, we use the scale-invariant bound
\[
\frac{|y\Phi_L'(y)|}{\Phi_L(y)}\leq 8,
\]
which is uniform in the averaging scale $L$.

Throughout this subsection, we fix the output vertical scale $V$
and the averaging scale $L\geq1$. We write
\[
\bar\delta_y f(x)=f(x)-f(x-ye_2).
\]
By the definition of $A_L$,
\begin{equation*}
\begin{aligned}
[u\cdot\nabla,A_L]g_V^2(x)
&=u(x)\cdot\nabla A_L(g_V^2)(x)
  -A_L(u\cdot\nabla g_V^2)(x)\\
&=\int_{\mathbb R}\Phi_L(y)\,
  \bar\delta_yu(x)\cdot\nabla(g_V^2)(x-ye_2)\,dy.
\end{aligned}
\end{equation*}
Since
\[
\partial_2(g_V^2)(x-ye_2)
=-\partial_y\big(g_V^2(x-ye_2)\big),
\]
integration by parts in $y$ gives
\[
\begin{aligned}
 \int_{\mathbb R}\Phi_L(y)\,
 \bar\delta_yu_2(x)\,\partial_2(g_V^2)(x-ye_2)\,dy =\int_{\mathbb R}
 \partial_y\big(\Phi_L(y)\bar\delta_yu_2(x)\big)
 g_V^2(x-ye_2)\,dy.
\end{aligned}
\]
Moreover,
\[
\partial_y\bar\delta_yu_2(x)
=\partial_2u_2(x-ye_2).
\]
Consequently,
\begin{align*}
[u\cdot\nabla,A_L]g_V^2
= &\int_{\mathbb R}\Phi_L(y)\,
 \bar\delta_yu_1(x)\,
 \partial_1(g_V^2)(x-ye_2)\,dy\nonumber\\
&+\int_{\mathbb R}\Phi_L'(y)\,
 \bar\delta_yu_2(x)\,g_V^2(x-ye_2)\,dy \nonumber\\
&+\int_{\mathbb R}\Phi_L(y)\,
 \partial_2u_2(x-ye_2)\,g_V^2(x-ye_2)\,dy.
\end{align*}

We estimate the three terms after localizing every factor in the
horizontal frequency variables. Fix a horizontal frequency triple
\[
\mathbf K=(K_1,K_2,K_3),\qquad
K=\max\{K_1,K_2,K_3\},
\]
and a vertical frequency index $R$. Set
\[
v_R=\mathcal R^\perp Q_{K_1}g_R,
\qquad
h_2=Q_{K_2}g_V,
\qquad
h_3=Q_{K_3}g_V.
\]
Thus the corresponding localized velocity block is
$v_R/w_R$, and the decompositions are
\[
Q_{K_1}u=\sum_R\frac{v_R}{w_R},
\qquad
u=\sum_{K_1,R}\frac{v_R}{w_R},
\qquad
 g_V^2=\sum_{K_2,K_3}h_2h_3.
\]
In particular, $K_1$ is the horizontal frequency of the velocity
factor, whereas $K$ is the maximum of the three horizontal input
frequencies. By Lemma~\ref{lem:riesz},
\begin{equation*}
\size((v_R)_1)\lesssim1,
\qquad
\size(\partial_2(v_R)_2)\lesssim K_1,
\qquad
\partial_2(v_R)_2=-\partial_1(v_R)_1.
\end{equation*}
The horizontal derivatives of the scalar blocks satisfy
\[
\size(\partial_1h_2)\lesssim K_2,
\qquad
\size(\partial_1h_3)\lesssim K_3.
\]

For use in Lemma~\ref{lem:product}, we regard the one-variable
averaging measure as the two-variable probability measure
\[
d\omega(y,z)=\Phi_L(y)\Phi_1(z)\,dy\,dz.
\]
The $z$-integration is redundant and has total mass one. It allows
us to use the same product lemma as in the preceding estimates.

\medskip
\noindent
\textbf{The first term: the horizontal derivative of $g_V^2$.}
For fixed $R$ and $\mathbf K$, we define
\[
I_{1;R,\mathbf K}
=\frac1{w_R}\int_{\mathbb R}\Phi_L(y)
 \bar\delta_y(v_R)_1(x)
 \partial_1(h_2h_3)(x-ye_2)\,dy.
\]
Using
\[
\partial_1(h_2h_3)
=(\partial_1h_2)h_3+h_2(\partial_1h_3),
\]
and
\[
\bar\delta_y(v_R)_1(x)
=(v_R)_1(x)-(v_R)_1(x-ye_2),
\]
we obtain four products. Their normalized factors and vertical
shifts are as follows:
\[
\begin{array}{c|c|c|c}
\text{term}&H_1&H_2&H_3\\ \hline
(v_R)_1(x)\partial_1h_2(x-ye_2)h_3(x-ye_2)
 &(v_R)_1&K_2^{-1}\partial_1h_2&h_3\\[1mm]
(v_R)_1(x-ye_2)\partial_1h_2(x-ye_2)h_3(x-ye_2)
 &(v_R)_1&K_2^{-1}\partial_1h_2&h_3\\[1mm]
(v_R)_1(x)h_2(x-ye_2)\partial_1h_3(x-ye_2)
 &(v_R)_1&h_2&K_3^{-1}\partial_1h_3\\[1mm]
(v_R)_1(x-ye_2)h_2(x-ye_2)\partial_1h_3(x-ye_2)
 &(v_R)_1&h_2&K_3^{-1}\partial_1h_3
\end{array}
\]
The corresponding shift patterns are $(0,y,y)$ and $(y,y,y)$,
both of which are admissible in Lemma~\ref{lem:shift}. The
coefficients of the terms in which the derivative falls on $h_2$
and $h_3$ are bounded respectively by $K_2/w_R$ and $K_3/w_R$.
Hence their total coefficient is bounded by
\[
E_{1;R,\mathbf K}
\lesssim\frac{K_2+K_3}{w_R}
\lesssim\frac K{w_R}.
\]
Since the averaging measure is a probability measure and the
coefficient is independent of $y,z$, Lemma~\ref{lem:product}
gives
\begin{equation}\label{eq:average-first-estimate}
\begin{aligned}
\int_{t_-}^t
\left|\left\langle p,I_{1;R,\mathbf K}\right\rangle\right|\,ds
&\lesssim \frac K{w_R}
\begin{cases}
T_N,&K\leq K_0,\\[1mm]
K^{-2a}(Y+1+\log N),&K>K_0.
\end{cases}
\end{aligned}
\end{equation}

\medskip
\noindent
\textbf{The middle term: the derivative of the averaging kernel.}
For fixed $R$ and $\mathbf K$, we set
\[
I_{2;R,\mathbf K}
=\frac1{w_R}\int_{\mathbb R}\Phi_L'(y)
 \bar\delta_y(v_R)_2(x)h_2(x-ye_2)h_3(x-ye_2)\,dy.
\]
The fundamental theorem of calculus yields
\[
\bar\delta_y(v_R)_2(x)
=y\int_0^1\partial_2(v_R)_2(x-\tau ye_2)\,d\tau.
\]
Therefore, we obtain
\begin{equation}\label{eq:average-middle-representation}
\begin{aligned}
I_{2;R,\mathbf K}
=\frac1{w_R}\int_0^1\int_{\mathbb R}
 y\Phi_L'(y)\,
 \partial_2(v_R)_2(x-\tau ye_2)
 h_2(x-ye_2)h_3(x-ye_2)\,dy\,d\tau.
\end{aligned}
\end{equation}
By incompressibility and Lemma~\ref{lem:riesz},
\[
\partial_2(v_R)_2=-\partial_1(v_R)_1,
\qquad
\size(\partial_2(v_R)_2)\lesssim K_1.
\]
After extracting $K_1$, the normalized velocity factor is
$K_1^{-1}\partial_2(v_R)_2$, while the other two factors are
$h_2$ and $h_3$. Their vertical shifts are
$(\tau y,y,y)$, which are admissible in Lemma~\ref{lem:shift}.
Relative to $d\omega(y,z)$, the coefficient is
\[
\kappa(y,z)=\frac{K_1}{w_R}
\frac{y\Phi_L'(y)}{\Phi_L(y)}.
\]
The scale-invariant kernel bound implies
\[
|\kappa(y,z)|\lesssim\frac{K_1}{w_R}
\leq\frac K{w_R}.
\]
Thus, for each fixed $\tau\in[0,1]$, Lemma~\ref{lem:product}
gives the same bound as in \eqref{eq:average-first-estimate}.
Integrating in $\tau$ and using
\eqref{eq:average-middle-representation}, we obtain
\begin{equation}\label{eq:average-middle-estimate}
\begin{aligned}
\int_{t_-}^t
\left|\left\langle p,I_{2;R,\mathbf K}\right\rangle\right|\,ds
&\lesssim \frac K{w_R}
\begin{cases}
T_N,&K\leq K_0,\\[1mm]
K^{-2a}(Y+1+\log N),&K>K_0.
\end{cases}
\end{aligned}
\end{equation}

\medskip
\noindent
\textbf{The third term: the vertical derivative of the velocity.}
For fixed $R$ and $\mathbf K$, we define
\[
I_{3;R,\mathbf K}
=\frac1{w_R}\int_{\mathbb R}\Phi_L(y)
 \partial_2(v_R)_2(x-ye_2)
 h_2(x-ye_2)h_3(x-ye_2)\,dy.
\]
Again, incompressibility gives
\[
\partial_2(v_R)_2=-\partial_1(v_R)_1,
\qquad
\size(\partial_2(v_R)_2)\lesssim K_1.
\]
After extracting $K_1$, the normalized factors are
\[
H_1=K_1^{-1}\partial_2(v_R)_2,
\qquad H_2=h_2,
\qquad H_3=h_3.
\]
All three factors have the same vertical shift $y$, an admissible
pattern in Lemma~\ref{lem:shift}. The coefficient is bounded by
$K_1/w_R\leq K/w_R$. Applying Lemma~\ref{lem:product}, we
obtain
\begin{equation}\label{eq:average-third-estimate}
\begin{aligned}
\int_{t_-}^t
\left|\left\langle p,I_{3;R,\mathbf K}\right\rangle\right|\,ds
&\lesssim \frac K{w_R}
\begin{cases}
T_N,&K\leq K_0,\\[1mm]
K^{-2a}(Y+1+\log N),&K>K_0.
\end{cases}
\end{aligned}
\end{equation}

Combining \eqref{eq:average-first-estimate},
\eqref{eq:average-middle-estimate}, and
\eqref{eq:average-third-estimate}, we find that for each fixed
$R$ and $\mathbf K$,
\[
\begin{aligned}
 \sum_{j=1}^3\int_{t_-}^t
\left|\left\langle p,I_{j;R,\mathbf K}\right\rangle\right|\,ds \lesssim \frac K{w_R}
\begin{cases}
T_N,&K\leq K_0,\\[1mm]
K^{-2a}(Y+1+\log N),&K>K_0.
\end{cases}
\end{aligned}
\]
We now sum this estimate over the vertical velocity index $R$,
while keeping the horizontal frequency triple $\mathbf K$ fixed.
By \eqref{eq:sum-weights},
\[
\sum_R\frac1{w_R}\lesssim1+\log N_0.
\]
Consequently, for every fixed $\mathbf K$,
\begin{equation*}
\begin{aligned}
 \sum_R\sum_{j=1}^3\int_{t_-}^t
\left|\left\langle p,I_{j;R,\mathbf K}\right\rangle\right|\,ds \lesssim K(1+\log N_0)
\begin{cases}
T_N,&K\leq K_0,\\[1mm]
K^{-2a}(Y+1+\log N),&K>K_0.
\end{cases}
\end{aligned}
\end{equation*}
Only after obtaining this estimate do we sum over the horizontal
frequency triples $(K_1,K_2,K_3)$. That final horizontal summation
is carried out in Section~\ref{subsec:horizontal-sums}.
In particular, the bound above is a fixed-triple estimate; it is
not an estimate for the full commutator with the horizontal
frequency sum already performed. This is the required vertical
coefficient bound for the commutator contribution to
Lemma~\ref{lem:source}.

\subsection{The two horizontal sums}
\label{subsec:horizontal-sums}

We now complete the proof of Lemma~\ref{lem:source} by summing
the estimates over the horizontal frequency scales. Recall that
\(K_1,K_2,K_3\) denote the horizontal input scales and that
\[
    K=\max\{K_1,K_2,K_3\}.
\]
For each fixed triple \((K_1,K_2,K_3)\), the preceding
subsections establish the vertical coefficient estimate
\begin{equation}\label{eq:horizontal-vertical-bound}
    \sum_{\text{vertical indices}} E
    \leq C K(1+\log N_0).
\end{equation}
Moreover, Lemma~\ref{lem:product} gives the corresponding
time-integrated product estimate
\begin{equation}\label{eq:horizontal-product-recalled}
\int_{t_-}^t |\langle p,W\rangle|\,ds
\lesssim E
\begin{cases}
    T_N, & K\leq K_0,\\[2mm]
    K^{-2a}(Y+1+\log N), & K>K_0.
\end{cases}
\end{equation}
Here \(K_0=N^{b/a}\geq 32\), and all constants are uniform
in the vertical scales, the averaging parameter, and the
time endpoints.

We count the horizontal frequency configurations and
then perform the low- and high-frequency summations separately.

\begin{proof}[Completion of the proof of Lemma~\ref{lem:source}]

\emph{Step 1. Counting the horizontal frequency configurations.}

The horizontal frequency scales are dyadic and start at \(1\).
Thus, for \(K=2^j\), there are exactly \(j+1\) possible
horizontal scales not exceeding \(K\).

For ordered pairs of horizontal scales, the number of
configurations whose maximum is exactly \(2^j\) is
\[
\begin{aligned}
\#\{(K_1,K_2):\max(K_1,K_2)=2^j\}
=(j+1)^2-j^2=2j+1.
\end{aligned}
\]
Similarly, for ordered triples,
\[
\begin{aligned}
\#\{(K_1,K_2,K_3):
          \max(K_1,K_2,K_3)=2^j\}
=(j+1)^3-j^3=3j^2+3j+1.
\end{aligned}
\]
In particular, the number of horizontal configurations
with maximum scale \(K=2^j\) is bounded by
\(C(1+\log K)^2\). This estimate also covers terms involving
only two horizontal input scales, by adjoining the fixed
scale \(K_3=1\).

Combining this counting estimate with
\eqref{eq:horizontal-vertical-bound}, we obtain
\begin{equation}\label{eq:count}
\sum_{\substack{K_1,K_2,K_3\\
                 \max(K_1,K_2,K_3)=K}}
\ \sum_{\text{vertical indices}} E
\leq
C K(1+\log K)^2(1+\log N_0),
\end{equation}
where the constant is independent of \(K\) and \(N\).

\medskip
\noindent
\emph{Step 2. The contribution of the low horizontal frequencies.}

Consider first the horizontal scales satisfying \(K\leq K_0\).
By \eqref{eq:horizontal-product-recalled}, the product estimate
at these scales contributes the factor \(T_N\). Therefore,
using \eqref{eq:count}, the total low-frequency contribution
is bounded by
\[
\begin{aligned}
\mathcal I_{\mathrm{low}}
&\lesssim
T_N(1+\log N_0)
\sum_{\substack{K\ {\rm dyadic}\\K\leq K_0}}
K(1+\log K)^2\\
&\leq
T_N(1+\log N_0)(1+\log K_0)^2
\sum_{\substack{K\ {\rm dyadic}\\K\leq K_0}}K.
\end{aligned}
\]
Since the horizontal scales are dyadic, we thus derive
\[
\sum_{\substack{K\ {\rm dyadic}\\K\leq K_0}}K
\leq 2K_0.
\]
Furthermore, \(N_0<N\) and \(K_0=N^{b/a}\leq N\), which yields that
\[
1+\log N_0\leq 1+\log N,
\qquad
1+\log K_0\leq 1+\log N.
\]
Consequently,
\begin{equation}\label{eq:horizontal-low-sum}
\mathcal I_{\mathrm{low}}
\lesssim
T_N K_0(1+\log N)^3.
\end{equation}

\medskip
\noindent
\emph{Step 3. The contribution of the high horizontal frequencies.}

We next consider \(K>K_0\). In this range, the product
estimate supplies the additional decay \(K^{-2a}\).
Combining this factor with the coefficient \(K\) in
\eqref{eq:count}, we obtain
\[
\begin{aligned}
\mathcal I_{\mathrm{high}}
\lesssim
(1+\log N_0)(Y+1+\log N)
\sum_{\substack{K\ {\rm dyadic}\\K>K_0}}
K^{1-2a}(1+\log K)^2.
\end{aligned}
\]
It remains to estimate the dyadic series.
Let \(K'\) be the smallest dyadic number strictly larger
than \(K_0\). Then
\[
    K_0<K'\leq 2K_0,
\]
and every dyadic scale larger than \(K_0\) can be written
uniquely as \(K=2^jK'\), \(j\geq0\). We thus have
\[
\begin{aligned}
\sum_{\substack{K\ {\rm dyadic}\\K>K_0}}
K^{1-2a}(1+\log K)^2=
\sum_{j=0}^{\infty}
(2^jK')^{1-2a}
\bigl(1+\log K'+j\log2\bigr)^2.
\end{aligned}
\]
Since \(K'\leq2K_0\), we have
\[
1+\log K'+j\log2
\leq C(1+\log K_0)(1+j).
\]
Since \(a>\frac{1}{2}\) and \(K'>K_0\), we obtain
\[
(K')^{1-2a}\leq K_0^{1-2a}.
\]
It follows that
\[
\begin{aligned}
 \sum_{\substack{K\ {\rm dyadic}\\ K>K_0}}
K^{1-2a}(1+\log K)^2 &\lesssim
K_0^{1-2a}(1+\log K_0)^2
\sum_{j=0}^{\infty}
2^{-(2a-1)j}(1+j)^2\\
&\lesssim
K_0^{1-2a}(1+\log K_0)^2,
\end{aligned}
\]
where in the last line we have used \(a>\frac{1}{2}\).
Using again \(K_0\leq N\) and \(N_0<N\), we conclude that
\begin{equation}\label{eq:horizontal-high-sum}
\mathcal I_{\mathrm{high}}
\lesssim
K_0^{1-2a}(Y+1+\log N)(1+\log N)^3.
\end{equation}

\medskip
\noindent
\emph{Step 4. Combination of the two horizontal contributions.}

Adding \eqref{eq:horizontal-low-sum} and
\eqref{eq:horizontal-high-sum}, we obtain
\[
\begin{aligned}
\mathcal I_{\mathrm{low}}+\mathcal I_{\mathrm{high}}
\lesssim
(1+\log N)^3
\big[
T_NK_0
+K_0^{1-2a}(Y+1+\log N)
\big].
\end{aligned}
\]
This is exactly the bound asserted in
\eqref{eq:source}.
The proof of Lemma~\ref{lem:source} is complete.
\end{proof}

\section{The uniform bound and global continuation}\label{sec:end}

\subsection{Bounding the integrated square differences}

Assume \eqref{astkye168} and \(N>N_0\). It follows from
\eqref{eq:time-scale} and \eqref{eq:balance} that
\[
 T_NK_0=(1+\log N)^2N^{-2b+b/a}=(1+\log N)^2N^{-\rho},\qquad
 K_0^{1-2a}=N^{(b/a)(1-2a)}=N^{-\rho}.
\]
Taking the supremum over \(V,L\) in \eqref{eq:energy-reduction} and
using Lemma~\ref{lem:source}, we find
\begin{align*}
\mu Y
 &\leq B^2+C(1+\log N)^3
        \big[T_NK_0+K_0^{1-2a}(Y+1+\log N)\big]\\
 &= B^2+C(1+\log N)^3N^{-\rho}
              \big[(1+\log N)^2+Y+1+\log N\big]\\
 &\leq B^2+C(1+\log N)^5N^{-\rho}
           +C(1+\log N)^3N^{-\rho}Y .
\end{align*}
Since \(\rho=b(2a-1)/a>0\), we may choose \(N_0\) sufficiently large so that, for
every \(N>N_0\)
\[
 C(1+\log N)^5N^{-\rho}\leq1,\qquad
 C(1+\log N)^3N^{-\rho}\leq\mu/2 .
\]
This gives \(\mu Y\leq B^2+1+\tfrac\mu2Y\), which ensures
\begin{equation}\label{eq:absorb}
  Y\leq\frac{2(B^2+1)}{\mu},
\end{equation}
uniformly in \(x_0\), \(t\) and \(N>N_0\).

\subsection{Improving the bound for every band}

\begin{proof}[Proof of Proposition~\ref{prop:vertical}]
Take \(V=N\) in \eqref{eq:source}. By
\eqref{eq:absorb}, we observe
\[
\int_{t_-}^t|\langle p,F_N\rangle|\,ds
 \leq C(1+\log N)^3N^{-\rho}
      \big[(1+\log N)^2+Y+1+\log N\big]
 \leq C(1+\log N)^5N^{-\rho}.
\]
Inserting this in \eqref{eq:output-reduction} and taking the supremum
over \(x_0\), one obtains
\begin{equation}\label{eq:high-final}
\|g_N(t)\|_{L^{\infty}}
 \leq \frac CN+\frac{CB}{\sqrt{1+\log N}}
           +C(1+\log N)^5 N^{-\rho}.
\end{equation}
The constants \(C\) above depend on
\(a,b,\mu,\nu\), the cutoffs and the initial data, but not on
\(N_0\); in particular \(B=4C_\chi M\) is fixed before \(N_0\). Noticing the following fact
\[
 \lim_{N\to\infty}
 \left(T_N+K_0^{-1}+(1+\log N)^5N^{-\rho}
       +N^{-1}+(1+\log N)^{-1/2}\right)=0,
\]
we can choose \(N_0\) sufficiently large so that, for every \(N>N_0\),
\begin{gather*}
 CN_0^{-2}\|\theta(t_*)\|_{H^6}\leq B/2,\qquad
 N_0^{-1}\|\theta(t_*)\|_{H^6}\leq1,\qquad
 T_N\leq1,\qquad K_0=N^{b/a}\geq32,\\
 C(1+\log N)^3 N^{-\rho}\leq\mu/2,\qquad
 C(1+\log N)^5N^{-\rho}\leq\min\{1,B/6\},\\
 C/N\leq B/6,\qquad CB/\sqrt{1+\log N}\leq B/6 ,
\end{gather*}
and \(N\) exceeds the threshold of Lemma~\ref{lem:source}.
With this choice, \eqref{eq:high-final} gives
\(\|g_N(t)\|_{L^{\infty}}\leq B/2\) for all \(N>N_0\), while
\eqref{eq:low-auto} gives the same for \(V\leq N_0\). This is the
implication \eqref{eq:assumption}. Lemma~\ref{lem:bootstrap} now yields
\[
 \sup_{t_*\leq t\leq T}\|\partial_2\theta(t)\|_{L^{\infty}}
   \lesssim B\sum_V\frac{V}{w_V}\leq 3BN_0 ,
\]
which implies \eqref{asd782}. In particular, the bound is uniform with respect to the terminal time \(T\), since the choice of \(N_0\) and all
constants in the preceding estimates are independent of \(T\).
\end{proof}

\subsection{Continuation in the energy space}

We recall that the local existence time in
Lemma~\ref{lem:local-existence} depends only on the
$H^2$-norm of the initial data. Thus, in order to establish
global existence, we first derive a uniform $H^2$-bound
on every finite maximal time interval.

\begin{proof}[Proof of Theorem~\ref{thm:global}]
Let $[0,T_{\max})$ be the maximal interval of existence
of the strong solution in the class
\eqref{eq:solution-class}. Suppose, for contradiction,
that $T_{\max}<\infty$. Fix
\[
0<t_*<T_{\max}.
\]
By the positive-time smoothing property,
\[
\theta(t_*)\in H^6(\mathbb R^2),
\]
and $\theta$ is smooth on every compact time interval
contained in $(0,T_{\max})$. Applying
Proposition~\ref{prop:vertical} with initial time $t_*$,
we obtain
\begin{equation}\label{eq:continuation-vertical}
\sup_{t_*\leq t<T_{\max}}
\|\partial_2\theta(t)\|_{L^\infty}
\leq C\bigl(\|\theta(t_*)\|_{H^6}\bigr)<\infty.
\end{equation}
The constant in this estimate is independent of the
right endpoint of the time interval.
Adding the differential form of
\eqref{eq:L2-identity} to \eqref{eq:H1-bound}, with the
constant $M$ evaluated at time $t_*$, gives
\[
\begin{aligned}
\frac{d}{dt}\|\theta(t)\|_{H^1}^2
 +\mu\|\Lambda_1^a\theta(t)\|_{H^1}^2
+\nu\|\Lambda_2^b\theta(t)\|_{H^1}^2 \leq C_M
\bigl(1+\|\partial_2\theta(t)\|_{L^\infty}\bigr)
\|\nabla\theta(t)\|_{L^{2}}^2.
\end{aligned}
\]
In view of \eqref{eq:continuation-vertical}, Gronwall's
inequality yields
\begin{equation}\label{eq:continuation-H1}
\sup_{t_*\leq t<T_{\max}}\|\theta(t)\|_{H^1}^2
+\int_{t_*}^{T_{\max}}
\left(
\|\Lambda_1^a\theta(t)\|_{H^1}^2
+\|\Lambda_2^b\theta(t)\|_{H^1}^2
\right)\,dt
\leq C_*,
\end{equation}
where $C_*<\infty$ may depend on $t_*$ and the initial
data, but is independent of $t<T_{\max}$.
Combining this estimate with the regularity of the solution
on $[0,t_*]$, we conclude that
\begin{equation}\label{eq:continuation-H1-global}
\sup_{0\leq t<T_{\max}}\|\theta(t)\|_{H^1}
+\|\Lambda_1^a\nabla\theta\|_{L^2(t_*,T_{\max};L^2)}
<\infty.
\end{equation}

We now use the $H^2$-level differential inequality
\eqref{tsdj098}. More precisely, for $t_*\leq t<T_{\max}$,
\begin{align}
\frac{d}{dt}\|\Delta\theta(t)\|_{L^{2}}^2
&+\mu\|\Lambda_1^a\Delta\theta(t)\|_{L^{2}}^2
+\nu\|\Lambda_2^b\Delta\theta(t)\|_{L^{2}}^2
\nonumber\\
&\leq
C\|\nabla\theta(t)\|_{L^{2}}^{\alpha}
\bigl(1+\|\Lambda_1^a\nabla\theta(t)\|_{L^{2}}^2\bigr)
\|\Delta\theta(t)\|_{L^{2}}^2,
\label{eq:continuation-H2-differential}
\end{align}
where
\[
\alpha=\frac{2(2a-1)}{4a-1}>0.
\]
Here and below, the constant $C$ may depend on the
parameters of the equation.
By \eqref{eq:continuation-H1-global}, the coefficient
on the right-hand side satisfies
\[
\begin{aligned}
\int_{t_*}^{T_{\max}}
\|\nabla\theta(t)\|_{L^{2}}^\alpha
\bigl(1+\|\Lambda_1^a\nabla\theta(t)\|_{L^{2}}^2\bigr)\,dt\leq
C_*\left(
T_{\max}
+\int_{t_*}^{T_{\max}}
\|\Lambda_1^a\nabla\theta(t)\|_{L^{2}}^2\,dt
\right)
<\infty.
\end{aligned}
\]
Consequently, Gronwall's inequality applied to
\eqref{eq:continuation-H2-differential} gives
\begin{equation*}
\sup_{t_*\leq t<T_{\max}}\|\Delta\theta(t)\|_{L^{2}}^2
+\int_{t_*}^{T_{\max}}
\left(
\|\Lambda_1^a\Delta\theta(t)\|_{L^{2}}^2
+\|\Lambda_2^b\Delta\theta(t)\|_{L^{2}}^2
\right)\,dt
<\infty.
\end{equation*}
Since the solution belongs to $C([0,t_*];H^2)$,
we further obtain
\begin{equation}\label{eq:uniform-H2-continuation}
\sup_{0\leq t<T_{\max}}\|\theta(t)\|_{H^2}
\leq \Gamma_2<\infty.
\end{equation}
In particular, the bound $\Gamma_2$ is independent of
the time $t<T_{\max}$.

By Lemma~\ref{lem:local-existence}, there exists a
positive time
\[
T_{\mathrm{loc}}=T_{\mathrm{loc}}(\Gamma_2)>0
\]
such that the solution with initial data
$\theta(t_0)$ exists on
$[t_0,t_0+T_{\mathrm{loc}}]$ whenever
\[
\|\theta(t_0)\|_{H^2}\leq\Gamma_2.
\]
Choose $t_0<T_{\max}$ sufficiently close to $T_{\max}$
so that
\[
T_{\max}-t_0<T_{\mathrm{loc}}(\Gamma_2).
\]
By \eqref{eq:uniform-H2-continuation}, the local existence
result applies to the initial data $\theta(t_0)$.
The resulting solution agrees with the original one on
their common interval by uniqueness. It therefore extends
the original solution beyond $T_{\max}$, contradicting
the maximality of $T_{\max}$.

We conclude that
\[
T_{\max}=\infty.
\]
The global $H^2$-bounds on every finite time
interval follow from the preceding estimates. Uniqueness
follows from the local uniqueness result and the standard
continuation argument.
\end{proof}

\appendix

\section{The proof of Lemma \ref{lem:riesz}}\label{app22}
The two components of $v=\mathcal R^\perp Q_{K_1}g_R$ have Fourier multipliers
\[
m_1(\xi_1,\xi_2)
=
\frac{-i\xi_2}{(\xi_1^2+\xi_2^2)^{1/2}}
\,\chi_{K_1}(\xi_1),\qquad
m_2(\xi_1,\xi_2)
=
\frac{i\xi_1}{(\xi_1^2+\xi_2^2)^{1/2}}
\,\chi_{K_1}(\xi_1),
\]
respectively, together with the vertical localization
already incorporated in \(g_R\).
We recall that
\[
\chi_{K_1}(\xi_1)
=
\chi(\xi_1/K_1)-\chi(2\xi_1/K_1).
\]
Thus, after the rescaling
\[
\xi_1=K_1z_1,\qquad \xi_2=Rz_2,
\]
the horizontal cutoff becomes
\[
\chi_{K_1}(K_1z_1)
=
\chi(z_1)-\chi(2z_1).
\]
In particular, its support is contained in a fixed compact
annulus:
\[
c_0\leq |z_1|\leq C_0,
\]
where \(c_0,C_0>0\) are independent of \(K_1\) and \(R\).
Moreover, all its derivatives are uniformly bounded.

The vertical support of the normalized block is contained
in a fixed bounded interval. For \(R>1\), it is also
separated from zero:
\[
c_1\leq |z_2|\leq C_1.
\]
For the lowest block \(R=1\), we only use
\(|z_2|\leq C_1\).

We distinguish two cases according to the relative sizes
of \(K_1\) and \(R\).

\medskip
\noindent
\textbf{Case 1: \(K_1\geq R\), with \(K_1>1\).}
For simplicity, we denote
\[
\varepsilon=\frac{R}{K_1}\in(0,1].
\]
After rescaling, the two Riesz multipliers become
\[
m_1(K_1z_1,Rz_2)
=
-i\frac{\varepsilon z_2}
{\big(z_1^2+\varepsilon^2z_2^2\big)^{1/2}},
\qquad
m_2(K_1z_1,Rz_2)
=
i\frac{z_1}
{\big(z_1^2+\varepsilon^2z_2^2\big)^{1/2}}.
\]
We first examine the denominator
\[
D_\varepsilon(z)
=
\big(z_1^2+\varepsilon^2z_2^2\big)^{1/2}.
\]
Since \(|z_1|\geq c_0\) on the horizontal support,
\[
D_\varepsilon(z)\geq |z_1|\geq c_0.
\]
On the other hand, since \(|z_1|\leq C_0\),
\(|z_2|\leq C_1\), and \(0<\varepsilon\leq1\),
we also have
\[
D_\varepsilon(z)
\leq (C_0^2+C_1^2)^{1/2}.
\]
Therefore, the following estimate holds uniformly in \(\varepsilon\)
\[
0<c_0\leq D_\varepsilon(z)\leq C.
\]
Importantly, the lower bound is independent of
\(\varepsilon\), which allows us to differentiate the
reciprocal powers of \(D_\varepsilon\) without losing
uniformity as \(\varepsilon\) tends to zero.
More precisely, let
\[
A_\varepsilon(z)
=
z_1^2+\varepsilon^2z_2^2.
\]
Then we have
\[
D_\varepsilon^{-1}=A_\varepsilon^{-1/2}.
\]
Every derivative of \(A_\varepsilon^{-1/2}\) is a finite
sum of terms of the form
\[
C A_\varepsilon^{-1/2-\ell}
\prod_{\nu=1}^{n}
\partial_{z_1}^{\alpha_\nu}
\partial_{z_2}^{\beta_\nu}A_\varepsilon,
\]
where the derivative orders are bounded by the prescribed
finite order.
Noticing $0<\varepsilon\leq1$, $|z_1|\leq C_0$ and $|z_2|\leq C_1$, we can show that all derivatives of \(A_\varepsilon\) are uniformly
bounded on the fixed support.
Furthermore, we obtain
\[
A_\varepsilon(z)\geq c_0^2.
\]
It follows that, for every fixed integer \(N\geq0\),
\[
\max_{\alpha+\beta\leq N}
\left\|
\partial_{z_1}^{\alpha}
\partial_{z_2}^{\beta}
D_\varepsilon^{-1}
\right\|_{L^{\infty}}
\leq C_N,
\]
with a constant independent of \(\varepsilon\).

The same conclusion holds for the products of
\(z_1,z_2\) with \(D_\varepsilon^{-1}\), since the
normalized support is bounded.

We can now estimate the two components separately.
For the first component, we write
\[
m_1(K_1z_1,Rz_2)
=
-i\varepsilon
\frac{z_2}{D_\varepsilon(z)}.
\]
The factor \(\varepsilon\) is independent of \(z\).
By the product rule and the preceding uniform derivative
bounds, we find
\[
\max_{0\leq i,j\leq8}
\left\|
\partial_{z_1}^i\partial_{z_2}^j
m_1(K_1z_1,Rz_2)
\right\|_{L^{\infty}}
\leq C\varepsilon.
\]
After including the fixed smooth localization cutoffs,
the same estimate remains valid. Hence, we get
\[
\size(v_1)\lesssim\frac{R}{K_1}.
\]

For the second component, we have
\[
m_2(K_1z_1,Rz_2)
=
i\frac{z_1}{D_\varepsilon(z)}.
\]
The above uniform derivative bounds allow us to show
\[
\max_{0\leq i,j\leq8}
\left\|
\partial_{z_1}^i\partial_{z_2}^j
m_2(K_1z_1,Rz_2)
\right\|_{L^{\infty}}
\leq C,
\]
which yields
\[
\size(v_2)\lesssim1.
\]
Combining the two estimates, we obtain
\[
\size(v_1)\lesssim\frac{R}{K_1},
\qquad
\size(v_2)\lesssim1
\]
whenever \(K_1\geq R\) and \(K_1>1\).

\medskip
\noindent
\textbf{Case 2: \(R>K_1\).} We set
\[
\varepsilon=\frac{K_1}{R}\in(0,1).
\]
Since \(K_1\geq1\) and \(R>K_1\), it follows that \(R>1\).
Thus the vertical annular localization implies
\[
c_1\leq |z_2|\leq C_1.
\]
In this case, the rescaled Riesz multipliers take the form
\[
m_1(K_1z_1,Rz_2)
=
-i\frac{z_2}
{\big(\varepsilon^2z_1^2+z_2^2\big)^{1/2}},
\qquad
m_2(K_1z_1,Rz_2)
=
i\varepsilon
\frac{z_1}
{\big(\varepsilon^2z_1^2+z_2^2\big)^{1/2}}.
\]
For simplicity, we define
\[
\widetilde D_\varepsilon(z)
=
\big(\varepsilon^2z_1^2+z_2^2\big)^{1/2}.
\]
Because \(|z_2|\geq c_1\), we have
\[
\widetilde D_\varepsilon(z)
\geq |z_2|\geq c_1.
\]
Similarly, the boundedness of the normalized support
gives
\[
\widetilde D_\varepsilon(z)\leq C.
\]
Consequently, we have
\[
0<c_1\leq\widetilde D_\varepsilon(z)\leq C
\]
uniformly in \(0<\varepsilon<1\).

To justify uniform bounds for all derivatives, observe that
\[
\widetilde A_\varepsilon(z)
=
\varepsilon^2z_1^2+z_2^2
\]
has uniformly bounded derivatives of every fixed order
on the normalized support, and
\[
\widetilde A_\varepsilon(z)\geq c_1^2.
\]
Applying the chain rule to
\(\widetilde A_\varepsilon^{-1/2}\), exactly as in
Case 1, yields
\[
\max_{\alpha+\beta\leq16}
\left\|
\partial_{z_1}^{\alpha}
\partial_{z_2}^{\beta}
\widetilde D_\varepsilon^{-1}
\right\|_{L^{\infty}}
\leq C.
\]
In particular, all derivatives up to the order required
in the definition of \(\size\) are uniformly bounded.

For the first component,
\[
m_1(K_1z_1,Rz_2)
=
-i\frac{z_2}{\widetilde D_\varepsilon(z)}.
\]
The numerator and all its derivatives are uniformly
bounded. Thus the product rule gives
\[
\max_{0\leq i,j\leq8}
\left\|
\partial_{z_1}^i\partial_{z_2}^j
m_1(K_1z_1,Rz_2)
\right\|_{L^{\infty}}
\leq C,
\]
which ensures
\[
\size(v_1)\lesssim1.
\]

For the second component,
\[
m_2(K_1z_1,Rz_2)
=
i\varepsilon
\frac{z_1}{\widetilde D_\varepsilon(z)}.
\]
It is not hard to check that
\[
\max_{0\leq i,j\leq8}
\left\|
\partial_{z_1}^i\partial_{z_2}^j
m_2(K_1z_1,Rz_2)
\right\|_{L^{\infty}}
\leq C\varepsilon.
\]
It follows that
\[
\size(v_2)\lesssim\frac{K_1}{R}.
\]
Combining the two cases, we have
\[
\size(v_1)\lesssim1,\qquad
\size(v_2)\lesssim
\min\left\{1,\frac{K_1}{R}\right\}.
\]

We next consider \(\partial_2v_1\).
On the Fourier side, differentiation in \(x_2\)
corresponds to multiplication by \(i\xi_2\).
Under the rescaling \(\xi_2=Rz_2\), this introduces
the factor \(iRz_2\).
Since \(|z_2|\leq C_1\), multiplication by \(z_2\)
preserves all the required uniform derivative bounds.
Consequently, we obtain
\[
\size(\partial_2v_1)
\lesssim R\size(v_1)
\lesssim R.
\]

For the other component, we use the divergence-free
condition
\[
\partial_1v_1+\partial_2v_2=0.
\]
Differentiation in \(x_1\) introduces the factor
\(iK_1z_1\) in the normalized multiplier. Since the
normalized horizontal support is bounded, multiplication
by \(z_1\) preserves the uniform derivative bounds.
Consequently,
\[
\operatorname{size}(\partial_1v_1)
\lesssim K_1\operatorname{size}(v_1)
\lesssim K_1\min\left\{1,\frac{R}{K_1}\right\}.
\]
It follows that
\[
\operatorname{size}(\partial_1v_1)
\lesssim\min\{K_1,R\}.
\]
Therefore, by incompressibility,
\[
\partial_2v_2=-\partial_1v_1,
\qquad
\operatorname{size}(\partial_2v_2)
\lesssim\min\{K_1,R\}.
\]

\medskip
\noindent
\textbf{The exceptional block \(K_1=R=1\).}
The preceding rescaling argument uses the separation
of the Fourier support from the origin in at least one
coordinate. When \(K_1=R=1\), we do not need such
a separation.
Indeed, by Plancherel's theorem and the boundedness of the
Riesz transform on \(L^2\),
\[
\|v\|_{L^{2}}
\leq \|Q_1g_1\|_{L^{2}}
\leq C\|g_1\|_{L^{2}}
\leq C\|\theta\|_{L^{2}}.
\]
Bernstein's inequality, applied to the bounded Fourier
support yields
\[
\|v\|_{L^{\infty}}
\leq C\|v\|_{L^{2}},
\qquad
\|\nabla v\|_{L^{\infty}}
\leq C\|v\|_{L^{2}}.
\]
Therefore,
\[
\|v\|_{L^{\infty}}+\|\nabla v\|_{L^{\infty}}
\leq C\|\theta\|_{L^{2}}
\leq CM
\lesssim B.
\]
This completes the proof of Lemma \ref{lem:riesz}.

\vskip .3in
\noindent \textbf{Statements and Declarations:} The authors declare that they have no conflicts of interest.
\vskip .1in

\noindent \textbf{Data availability:} Since this work is theoretical in nature, no datasets were generated or analyzed.

\vskip .1in
\noindent \textbf{Declaration of AI Use:}
Generative AI tools were used in developing and revising mathematical arguments and in drafting and editing the exposition. All mathematical statements, proofs, and references were independently checked, revised, and finalized by the authors. The authors take full responsibility for the content of this paper.

\vskip .1in \noindent \textbf{Acknowledgments}\,\,
Wen was supported by the National Natural Science Foundation of China (Grant No. 11901251) and Jiangsu Normal University High-Quality Talent Development Program (Grant No. JSNUGZL2026074).
Ye was supported by the National Natural Science Foundation of China (Grant No. 12671274).

\end{document}